\documentclass[11pt]{article}
\usepackage[T1]{fontenc}
\usepackage{amsmath,amsfonts,amsthm,amssymb,mathtools}
\usepackage{mathrsfs,graphicx,color,latexsym,tikz,calc}
\usepackage[colorlinks,bookmarksopen,bookmarksnumbered,citecolor=blue,linkcolor=red,urlcolor=blue]{hyperref}
\usepackage{enumitem}
\usepackage{authblk}
\usepackage{booktabs,array}
\usepackage{caption}
\IfFileExists{overarrows.sty}{%
  \usepackage[noesvect,overrightarrow,overleftrightarrow,old-arrows]{overarrows}%
}{\usepackage{lmodern}}
\usetikzlibrary{shadows}
\usetikzlibrary{patterns,arrows,decorations.pathreplacing}

\newtheorem{theorem}{Theorem}
\newtheorem{lemma}{Lemma}

\newtheorem{proposition}{Proposition}

\makeatletter
\def\lrharpoonfill@#1{%
  \arrowfill@
    \leftharpoonup
    \relbar
    \rightharpoonup
    \scriptstyle
}
\newcommand{\lrbjt}{%
  \mathpalette{\overarrow@\lrharpoonfill@}%
}
\makeatother

\newcommand{\dr}{\lrbjt{r}}

\IfFileExists{overarrows.sty}{\newcommand{\bK}{\overleftrightarrow*{K}\!}}{\newcommand{\bK}{\overleftrightarrow{K}\!}}
\IfFileExists{overarrows.sty}{\newcommand{\dP}{\overrightarrow*{P}}}{\newcommand{\dP}{\overrightarrow{P}}}

\allowdisplaybreaks[1]
\AddToHook{env/abstract/begin}{\emergencystretch=5em}

\begin{document}

\title{\bf \Large Three-colour directed Ramsey numbers of directed paths}

\author{Junying Lu$^1$}
\author{Yaojun Chen$^{2,}$\footnote{Corresponding author. yaojunc@nju.edu.cn.}}
\affil{\small $^1$School of Mathematics and Statistics, Nanjing University of Science and Technology,\\
Nanjing 210094, P.R. CHINA\\
$^2$School of Mathematics, Nanjing University, Nanjing 210093, P.R. CHINA}
\date{}

\maketitle

\begin{abstract}
Let $\bK_N$ denote the complete symmetric digraph on $N$ vertices.
For a digraph $D$, the $k$-colour directed Ramsey number $\dr(D,k)$
is the least positive integer $N$ such that every $k$-colouring
of the arcs of $\bK_N$ contains a monochromatic copy of $D$.
Let $\dP_n$ denote the directed path on $n$ vertices.
Gy\'arf\'as and Lehel (1973) and, independently, Williamson (1973)
proved that $\dr(\dP_n,2)=2n-3$ for every $n\ge3$.
For $k\ge3$, the exact value of $\dr(\dP_n,k)$ remains unknown
in general. In this paper,
we study the three-colour case and prove that, for every $n\ge3$,
\[
\dr(\dP_n,3)=\left\lfloor\frac{3n^2-12n+18}{2}\right\rfloor+1.
\]
Moreover, we determine the off-diagonal directed Ramsey number $\dr(\dP_n,\dP_n,\dP_{n'})$ for all integers $n'\ge n\ge3$.

\vskip 2mm
\noindent {\it AMS classification:} 05C20, 05C55\\[1mm]
\noindent {\it Keywords:} Directed Ramsey number; Directed path; Complete symmetric digraph
\end{abstract}

\baselineskip=0.202in

\section{Introduction}
All digraphs considered in this paper are finite and have no loops or parallel arcs.
The order of a digraph is its number of vertices.
For a positive integer $N$, let $\bK_N$ denote the complete
symmetric digraph on $N$ vertices, containing both arcs $(x,y)$
and $(y,x)$ for every pair of distinct vertices $x,y$.
For digraphs $D_1,\ldots,D_k$, the directed Ramsey number $\dr(D_1,\ldots,D_k)$ is the least positive integer $N$, if it exists, such that every $k$-colouring of the arcs of $\bK_N$ contains a copy of $D_i$ in colour $i$ for some $i\in[k]$. When $D_1=\cdots=D_k=D$, we denote this number by $\dr(D,k)$.

Harary and Hell \cite{HararyHell} established the following fundamental finiteness criterion.

\begin{theorem}[Harary and Hell \cite{HararyHell}]
\label{thm:directed-ramsey-finiteness}
For digraphs $D_1,\ldots,D_k$, each containing at least one arc, the directed Ramsey number $\dr(D_1,\ldots,D_k)$ is finite if and only if all but at most one of $D_1,\ldots,D_k$ are acyclic.
\end{theorem}

Let $\dP_n$ denote the directed path on $n$ vertices. Gy\'arf\'as and Lehel \cite{GyLe} and, independently, Williamson \cite{Williamson} determined its two-colour directed Ramsey number using a theorem of Raynaud \cite{Raynaud}.
\begin{theorem}[Gy\'arf\'as and Lehel \cite{GyLe}, Williamson \cite{Williamson}]\label{thm:two-colour-paths}
For every $n\ge3$, $\dr(\dP_n,2)=2n-3$.
\end{theorem}
For more than two colours, an upper bound on the $k$-colour directed Ramsey number of a path follows by combining this formula with the following classical theorem on chromatic number and directed paths.
\begin{theorem}[Gallai \cite{Gallai}, Hasse \cite{Hasse}, Roy \cite{Roy}, Vitaver \cite{Vitaver}]
\label{thm:ghrv}
Every digraph whose underlying graph has chromatic number at least $n$
contains a directed path on $n$ vertices.
\end{theorem}
For $k\ge3$, Theorem \ref{thm:ghrv} implies $\dr(\dP_n,k)-1\le(n-1)(\dr(\dP_n,k-1)-1)$. Applying this inequality repeatedly and using Theorem \ref{thm:two-colour-paths} yields $\dr(\dP_n,k)\le2(n-2)(n-1)^{k-2}+1$ for $n\ge3$ and $k\ge2$.
Taking $k=3$ in this bound yields $\dr(\dP_n,3)\le2n^2-6n+5$ for every $n\ge3$. On the other hand, a standard block construction \cite{BucicLetzterSudakov} shows that $\dr(\dP_n,3)\ge(n-1)^2+1$ for every $n\ge2$.
Partition the vertices of $\bK_{(n-1)^2}$ into classes
$V_1,\ldots,V_{n-1}$, each of size $n-1$.
Colour all arcs within each class green.
For $i<j$, colour all arcs from $V_i$ to $V_j$ red and all arcs
from $V_j$ to $V_i$ blue.
Along a red or blue directed path, the class indices are strictly
increasing or strictly decreasing, respectively, while every green
directed path lies in a single class.
Thus every monochromatic directed path has at most $n-1$ vertices.

Our main result is as follows.
\begin{theorem}\label{thm:main}
For all integers $n'\ge n\ge3$,
\[
\dr(\dP_n,\dP_n,\dP_{n'})=(n-1)(n'-1)+2\left\lfloor\frac{(n-4)^2}{4}\right\rfloor+1.
\]
In particular, for every $n\ge3$,
\[
\dr(\dP_n,3)=\left\lfloor\frac{3n^2-12n+18}{2}\right\rfloor+1.
\]
\end{theorem}

We now describe the strategy for the proof of Theorem \ref{thm:main}. For the lower bound, we recursively combine smaller colourings and assign integer intervals to each part in each colour to control the orders of monochromatic paths. For the upper bound, we use the depths in two spanning out-forests of the red and blue subdigraphs to partition the vertices into cells of a square array. We count the vertices on one side of the diagonal using a green spanning out-forest. On the other side, we extend green paths along the rows and columns of a rectangle. Comparing the two counts gives the matching upper bound.

The paper is organised as follows. Section \ref{sec:construction} proves the recursive lower bound.
Section \ref{sec:upper} establishes the general upper bound.

\section{The lower bound}\label{sec:construction}

For a positive integer $m$, let $[m]=\{1,\ldots,m\}$. For nonempty integer intervals $I,J$, we write $I<J$ if $\max I<\min J$.

\begin{lemma}\label{lem:composition}
Let $\mathcal M$ be a partition of the vertex set of a $3$-coloured complete symmetric digraph $D$ into nonempty parts. For each colour $\gamma\in\{R,B,G\}$, let $m_\gamma$ be a positive integer and assign to each $A\in\mathcal M$ a nonempty integer interval $J_\gamma(A)\subseteq[m_\gamma]$. Suppose that the following conditions hold.
\begin{enumerate}[label=\textup{(\roman*)},leftmargin=3.2em]
\item For each $A\in\mathcal M$ and each colour $\gamma$, every directed path of colour $\gamma$ in $D[A]$ has at most $|J_\gamma(A)|$ vertices.
\item For every ordered pair of distinct parts $A,B\in\mathcal M$, all arcs from $A$ to $B$ have the same colour $\chi(A,B)$ and $J_{\chi(A,B)}(A)<J_{\chi(A,B)}(B)$.
\end{enumerate}
Then every directed path of colour $\gamma$ in $D$ has at most $m_\gamma$ vertices.
\end{lemma}

\begin{proof}
Let $P$ be a directed path of colour $\gamma$. Decompose $P$ into maximal consecutive subpaths $P_1,\ldots,P_s$, each contained in a single part $A_i\in\mathcal M$. For $1\le i<s$, we have $\chi(A_i,A_{i+1})=\gamma$, so $J_\gamma(A_i)<J_\gamma(A_{i+1})$ by (ii). Thus the intervals $J_\gamma(A_i)$ are pairwise disjoint subsets of $[m_\gamma]$.

By (i), $|V(P_i)|\le |J_\gamma(A_i)|$ for every $i$. Consequently,
\[
|V(P)|=\sum_{i=1}^s |V(P_i)|\le\sum_{i=1}^s |J_\gamma(A_i)|\le m_\gamma. \qedhere
\]
\end{proof}

Let $m'\ge m\ge4$ be integers and let $m_R=m_B=m$ and $m_G=m'$. Suppose that the arcs of $\bK_N$ are coloured red, blue and green so that every directed path of colour $\gamma$ has at most $m_\gamma-2$ vertices for each $\gamma\in\{R,B,G\}$.

We take this coloured digraph as the core $C$ and add six outer parts as shown in Table \ref{tab:construction}. In the column corresponding to colour $\gamma$, let
\[
 L=\{1\},\quad I=\{2,\ldots,m_\gamma-1\}
 \quad\text{and}\quad H=\{m_\gamma\}.
\]
Thus $L<I<H$ and $|I|=m_\gamma-2$ in each column.

\begin{table}[htbp]
\centering
\caption{The parts and interval assignments in the recursive construction.}
\label{tab:construction}
\vspace{6pt}
\renewcommand{\arraystretch}{1.18}
\begin{tabular}{c c c c c c}
\toprule
part & $J_R$ & $J_B$ & $J_G$ & order & internal colouring\\
\midrule
$C$     & $I$ & $I$ & $I$ & $N$   & given colouring\\
$M_R^-$ & $I$ & $L$ & $H$ & $m-2$ & red\\
$M_R^+$ & $I$ & $H$ & $L$ & $m-2$ & red\\
$M_B^-$ & $L$ & $I$ & $H$ & $m-2$ & blue\\
$M_B^+$ & $H$ & $I$ & $L$ & $m-2$ & blue\\
$M_G^-$ & $L$ & $H$ & $I$ & $m'-2$ & green\\
$M_G^+$ & $H$ & $L$ & $I$ & $m'-2$ & green\\
\bottomrule
\end{tabular}
\end{table}

The core $C$ satisfies condition (i) of Lemma \ref{lem:composition} by assumption. For each colour $\gamma$, both $M_\gamma^-$ and $M_\gamma^+$ have $m_\gamma-2$ vertices and all their internal arcs have colour $\gamma$. Thus the six outer parts also satisfy (i).

The following lemma allows us to colour the arcs between distinct parts so that condition (ii) of Lemma \ref{lem:composition} holds.

\begin{lemma}\label{lem:separation}
For any two distinct parts $A,B$ in Table \ref{tab:construction}, there is a colour $\gamma$ with $J_\gamma(A)<J_\gamma(B)$ and a colour $\tau$ with $J_\tau(B)<J_\tau(A)$.
\end{lemma}

\begin{proof}
Replace $L,I,H$ in each column of Table \ref{tab:construction} by $1,2,3$, respectively. The seven resulting triples are distinct and each has coordinate sum $6$. Thus, for any two of them, the first has a smaller entry in one coordinate and a larger entry in another. Since the replacement preserves the order of the intervals in each column, the result follows.
\end{proof}

For integers $m'\ge m\ge2$, let $F(m,m,m')$ denote the largest order of a complete symmetric digraph whose arcs can be coloured red, blue and green so that red and blue directed paths have at most $m$ vertices and green directed paths have at most $m'$ vertices. Thus $\dr(\dP_n,\dP_n,\dP_{n'})=F(n-1,n-1,n'-1)+1$ for $n'\ge n\ge3$.
\begin{proposition}\label{prop:extension}
For all integers $m'\ge m\ge4$,
\begin{equation}\label{eq:recurrence}
 F(m,m,m')\ge F(m-2,m-2,m'-2)+4(m-2)+2(m'-2).
\end{equation}
\end{proposition}

\begin{proof}
Take $N=F(m-2,m-2,m'-2)$ and use the construction in Table \ref{tab:construction}. For each ordered pair of distinct parts $A,B$, choose a colour $\gamma$ with $J_\gamma(A)<J_\gamma(B)$ by Lemma \ref{lem:separation}. Colour all arcs from $A$ to $B$ with $\gamma$.

By Lemma \ref{lem:composition}, every red or blue directed path has at most $m$ vertices and every green directed path has at most $m'$ vertices. Since the six outer parts contain $4(m-2)+2(m'-2)$ vertices in total, the result follows.
\end{proof}

\begin{theorem}\label{thm:lower}
For all integers $m'\ge m\ge2$,
\[
 F(m,m,m')\ge mm'+2\left\lfloor\frac{(m-3)^2}{4}\right\rfloor.
\]
\end{theorem}

\begin{proof}
We proceed by induction on $m$. For $m=2,3$, partition the vertices of $\bK_{mm'}$ into $m$ classes of size $m'$ and colour the arcs as in the introduction. Every red or blue directed path meets each class at most once, while every green directed path lies in a single class. Thus $F(m,m,m')\ge mm'$, as required.

Suppose that $m\ge4$. By \eqref{eq:recurrence} and the induction hypothesis,
\begin{align*}
 F(m,m,m')
 &\ge (m-2)(m'-2)+2\left\lfloor\frac{(m-5)^2}{4}\right\rfloor
       +4(m-2)+2(m'-2)\\
 &=mm'+2\left\lfloor\frac{(m-3)^2}{4}\right\rfloor,
\end{align*}
where the equality follows from $(m-3)^2=(m-5)^2+4(m-4)$. This completes the proof.
\end{proof}

\section{The general upper bound}\label{sec:upper}
In view of Theorem \ref{thm:lower}, it remains to prove the following theorem.

\begin{theorem}\label{thm:upper}
Let $m$ and $m'$ be integers with $m'\ge m\ge2$. Suppose the arcs of $\bK_N$ are coloured red, blue and green. If every red or blue directed path has at most $m$ vertices and every green directed path has at most $m'$ vertices, then
\begin{equation}\label{eq:order-upper-new}
 N\le mm'+2K(m),\quad\text{where}\quad K(m)=\left\lfloor\frac{(m-3)^2}{4}\right\rfloor.
\end{equation}
\end{theorem}
Suppose to the contrary that \eqref{eq:order-upper-new} fails. By taking an induced subdigraph $D$, we may assume that $N=mm'+2K(m)+1$. All paths below are directed and have distinct vertices. We use $x_+=\max\{x,0\}$ and take an empty maximum of nonnegative integers to be zero.

Green paths from below the diagonal of the depth array will be extended through a rectangle above it. Comparing their initial values with the row and column sizes in the two remaining triangles leads to \eqref{ub:e9}. We then study the paths meeting at the corner of the rectangle.

\subsection{Forest coordinates}\label{fd:sec}
El Sahili and Kouider \cite{ElSahiliKouider} used spanning out-forests to study directed paths. In such a forest the depth of a vertex is the order of the path from its root.

\begin{lemma}\label{fd:unique-min}
Every finite digraph has a spanning out-forest in which each directed path of the digraph has a unique vertex of minimum depth.
\end{lemma}
\begin{proof}
A source component is a strongly connected component with no arc entering it. In each round we delete one vertex from each source component of the remaining digraph. The vertices deleted in the first round are the roots.

Let $S$ be a source component in round $t\ge2$. Some vertex deleted in round $t-1$ sends an arc to $S$. Otherwise $S$ was already a source component then and would have lost a vertex. Choose such an arc, delete its head and include the arc in the forest.

The depth of a vertex is its round of deletion. When a path first loses a vertex, it meets just one source component, since no arc enters such a component. Thus it loses just one vertex in that round.
\end{proof}

Fix a forest as in Lemma \ref{fd:unique-min}. A \emph{representative} of $v$ at depth $i$ is the end of a path from $v$ reaching depth $i$ with all preceding depths greater than $i$. In particular, $v$ represents itself at its own depth.

\begin{lemma}\label{fd:ancestor}
Any representative of $v$ at depth $i$ is the unique vertex of depth $i$ on the forest path to $v$. No arc joins vertices with distinct representatives at the same depth. In particular, every arc that does not increase depth goes to a strict ancestor.
\end{lemma}
\begin{proof}
Suppose first that $v=w$ or $(v,w)$ is an arc. Let $y$ have depth $i$ on the forest path to $v$, and let $x$ represent $w$ at depth $i$. Follow the forest path from $y$ to $v$, then $(v,w)$ if $v\ne w$, and finally a path witnessing that $x$ represents $w$. If $x\ne y$, deleting closed subwalks leaves a path with two vertices of minimum depth, contrary to Lemma \ref{fd:unique-min}.

Taking $v=w$ proves the first assertion and the arc case proves the second. The ends of an arc have distinct depths, and if the depth decreases, the head represents the tail.
\end{proof}

Choose forests as in Lemma \ref{fd:unique-min} for the three colours. The three depths determine each vertex, since the ends of any arc differ in depth in its colour. This and the next lemma remain true on a subset if we choose the green forest only on that subset.

\begin{lemma}\label{fd:positive-fork}
In any depth triple, at most one coordinate can be increased with the other two fixed to obtain another depth triple.
\end{lemma}
\begin{proof}
Suppose by symmetry that increasing only the red depth of $p$ gives $q$, and increasing only the blue depth gives $z$. Then $(q,p)$ is red and $(z,p)$ blue. Thus $q,z$ have distinct red representatives $p,z$ at the red depth of $p$, and distinct blue representatives $q,p$ at its blue depth. By Lemma \ref{fd:ancestor}, $(q,z)$ can be neither red nor blue. Their equal green depths exclude green.
\end{proof}

Fix the red and blue forests on $D$. For each $v$, let $r_v$ and $m+1-s_v$ be its red and blue depths. Thus $r_v,s_v\in[m]$. The \emph{cell} $(i,j)$ consists of all $v$ with $r_v=i$ and $s_v=j$, so column $j$ corresponds to blue depth $m+1-j$. All arcs within a cell are green. We write $v=(i,j)$ for a vertex in this cell, $F_i^*=(i,i)$ and $n_i=|F_i^*|$.

Take $h\in\{\lfloor m/2\rfloor,\lceil m/2\rceil\}$, $k=m-h$ and $d=h+1$. Partition the vertices into
\[
\begin{aligned}
 U&=\{v:r_v>s_v\}, & C&=\{v:r_v\le h<s_v\},\\
 A&=\{v:r_v\le s_v\le h\}, & B&=\{v:h<r_v\le s_v\}.
\end{aligned}
\]
Interchanging red and blue sends $(r,s)$ to $(m+1-s,m+1-r)$ and $h$ to $k$. This \emph{reflection} exchanges the rows of $A$ with the columns of $B$ and preserves $U,C$.

\subsection{\texorpdfstring{Counting the vertices of $U$}{Counting the vertices of U}}\label{ub:s2}
Construct the green forest on $U$ as in Lemma \ref{fd:unique-min}. In each source component all vertices are eligible initially, and thereafter only those receiving a green arc from the preceding round are eligible. For use in Lemma \ref{ub:three}, prefer eligible vertices outside $(d,h)$. Within $(d,h)$ prefer one with representatives outside $U$ at both red depth $h$ and blue coordinate $d$. Reflection takes $(d,h)$ to $(k+1,k)$ and interchanges the two requirements, so we may keep the same forest.

Let $g(v)$ be the green depth of $v$. We count $U$ one layer at a time. In layer $t$ regard each $v=(r,s)$ with $g(v)=t$ as an arc from $s$ to $r$ on $[m]$. The arcs are distinct since the depth triples are distinct. An arc has a \emph{head mark} if another arc in this layer has the same tail and a larger head, and a \emph{tail mark} if another has the same head and a smaller tail. These changes increase the red and blue depths, respectively. A later occurrence of the same cell increases the green depth. By Lemma \ref{fd:positive-fork}, an arc cannot have both marks and each marked cell occurs in no higher layer.

At each tail the arc with largest head uses the outgoing position. At each head the arc with smallest tail uses the incoming position. Thus a marked arc uses only the position at its marked end. For $i\le h$ let $g_i$ be the last layer containing an arc with tail $i$, or zero if none exists. For $i\ge d$ use the head instead. In layer $t$ we count one position for each $i$ with $t\le g_i$, outgoing for $i\le h$ and incoming for $i\ge d$. Let $P_{0,t}$ count the unused positions among these.

Call $v$ \emph{crossing} if $s_v\le h<r_v$. In layer $t$ let $q_t$ count unmarked crossing arcs. The \emph{central marks} are the head marks at $h$ and the tail marks at $d$, counted by $x_t$ and $z_t$, respectively. For $i\le h$ let $S_i$ count the cells $(j,i)$ with $i<j<h$ never receiving a head mark. Define $S_i$ for $i\ge d$ by reflection. In particular, $S_h=S_d=0$.

\begin{lemma}\label{ub:l3}
Let $T=\sum_t(q_t-x_t-z_t+P_{0,t})$. Then
\begin{equation}\label{ub:e2}
 |U|=\sum_{i=1}^m g_i+K(m)-\sum_{i=1}^m S_i-T
 \quad\text{and}\quad T\ge-1.
\end{equation}
\end{lemma}
\begin{proof}
Among the $\sum_i g_i-\sum_t P_{0,t}$ used positions, each unmarked crossing arc counts twice. The arcs missed are those marked at a head $i\le h$ or a tail $j\ge d$. Apart from the central marks these number $\binom{h-1}{2}+\binom{k-1}{2}-\sum_i S_i=K(m)-\sum_i S_i$, since each cell is marked at most once. All other arcs count once, proving the identity.

To bound $T$, we \emph{extend} a marked arc in its layer by increasing the head for a head mark or decreasing the tail for a tail mark, fixing the other end. As $r-s$ increases, we eventually reach an unmarked arc. For a central mark the first extension is crossing, as are all subsequent ones.

We claim that the first and last vertices of a nonempty sequence of extensions are joined in both directions in the colour of the first step, red for a head mark and blue for a tail mark. For one step the other two depths agree. Combine successive steps of the same colour and suppose by symmetry that the first two steps are red and blue. By induction the second vertex is joined to the last in both directions in blue. Thus it represents the last at the blue depth of the first. Lemma \ref{fd:ancestor} excludes blue between the first and last vertices, and their common layer excludes green.

Two arcs marked at the same head would give one of them both marks. Thus $x_t,z_t\le1$ by symmetry. A negative summand requires $x_t=z_t=q_t=1$ and $P_{0,t}=0$. Both marks then extend to the same $Q$. We show why this cannot happen twice.

Suppose that in one layer $Q$ is joined in both directions to $x=(b,s_x)$ in red and to $z=(r_z,e)$ in blue, where $r_Q,r_z>b$ and $s_Q,s_x<e$. No vertex $Y$ in a higher layer can have both a red representative $x'\ne x$ at $b$ and a blue representative $z'\ne z$ at $e$. Otherwise both arcs between $Q$ and $Y$ are green. A green arc between $Y$ and either $x$ or $z$ would yield a green path with two vertices of minimum depth. By Lemma \ref{fd:ancestor}, $(x,Y)$ is blue and $(z,Y)$ is red. Hence $x$ has blue representative $z'$ and $z$ has red representative $x'$, leaving no colour for $(x,z)$. For fixed $b,e$, a second such triple in a higher layer is therefore impossible.

When $x_t=z_t=q_t=1$, we have $r_Q>d$ and $s_Q<h$. Taking $b=h$ and $e=d$ excludes a second such layer. Hence $T\ge-1$.
\end{proof}

\subsection{\texorpdfstring{Extending green paths in $C$}{Extending green paths in C}}\label{ub:s3}

We extend one green path for each row and column of $C$. These $m$ paths may intersect. A path together with its value, at most its order, forms a \emph{record}. Let $W_i$ denote the maximum initial value of record $i$ under the following rules.

For row $i\le h$ we allow the empty path of value zero or a green path in $U\cup A$ ending at $v$ with $r_v\ge i$ and $s_v\le h$. If $v\in U$, the path must avoid all strict descendants of $v$ in the green forest, and every vertex of the path in $A$ must have a red representative in row $i$ of $A$.

We count the path \emph{in full}, with value equal to its order, if it is empty or $v$ has a red representative in row $i$ of $U\cup A$. Otherwise we allow only the \emph{root path} to $v\in U$, that is, the forest path from its root to $v$. We deduct one from its order and call the record \emph{discounted}. For $i<h$ a discounted path must also satisfy $s_v=i$, so its order is at most $g_i$. Reflection gives the column rules with $B$ and blue representatives.

For the central row $h$ and column $d$ we impose further restrictions. Let
\[
 V_h=\{v\in U:r_v\ge h,\ s_v\le h\}\quad\text{and}\quad
 V_d=\{v\in U:r_v\ge d,\ s_v\le d\}.
\]
A path \emph{enters} a cell if a green arc leads from its last vertex to the cell. The empty path can start in any nonempty cell. On entering a previously unvisited cell we can traverse all its vertices.

If $n_h\le1$, row $h$ may start with the empty path, a root path ending in $V_h$, or a green path in $U\cup F_h^*$ ending in $F_h^*$. For $n_h\ge2$ we allow only a root path ending in $V_h$ followed by all of $F_h^*$, or the cell alone. Thus $W_h$ in this case is $n_h$ plus the maximum depth in $V_h$ from which one can enter $F_h^*$. Use reflection for column $d$.

\begin{lemma}\label{ub:l4}
The records can be extended through $C$ so that at each cell of order $u$ the row and column values each increase by at least $(u-1)_+$ and their sum increases by at least $u$. In particular,
\begin{equation}\label{ub:e3}
 |C|\le mm'-\sum_{i=1}^m W_i.
\end{equation}
\end{lemma}
\begin{proof}
Choose paths attaining the initial values. Process the cells in any order in which columns increase along each row and rows decrease along each column.

Before $(i,j)$ the row end $v$, if present, satisfies $r_v\ge i$, $s_v<j$, and the column end $w$ satisfies $r_w>i$, $s_w\le j$. The same inequalities hold for all vertices of the respective paths in $C$, so neither has visited $(i,j)$. A vertex is \emph{represented} for the row if it has a red representative in row $i$ before column $j$, and for the column if it has a blue representative in column $j$ below row $i$. Each end is represented unless its record is discounted.

Initially all records are \emph{ordinary}. After traversing a cell we may copy the path to the other record if the gains satisfy the stated bounds. The receiving record is then \emph{copied}. A copied column path ends in its own column of $C$, in a cell processed since the last start.

To avoid repeated vertices we maintain two conditions.
\begin{enumerate}[label=\textup{(\roman*)},leftmargin=3em]
\item If a path ends in $U$, it contains no strict descendant of its last vertex, and every vertex of the path outside $U$ is represented for this record.
\item If the last vertex of a row path is outside $U$ and occurs without a representative on an ordinary column path, every vertex of the row path outside $U$ is represented for the row.
\end{enumerate}
Initially (i) holds by definition and (ii) follows from $A\cap B=\varnothing$. To restart, we check (i), (ii) and the coordinate and representation conditions with all records regarded as ordinary. Each discounted path must still be a root path and all paths must avoid the remaining cells.

Each vertex outside $U$ added to a column path that remains ordinary is represented for that column. Hence no vertex of a cell processed since the last start can occur unrepresented on such a path.

An empty cell needs no change. Suppose $u\ge2$. Traverse the cell with each path that can enter it, starting there if the path is empty. By Lemma \ref{fd:ancestor} an end sends at most one red and one blue arc to the cell. Distinct representatives exclude red for a full row and blue for a full column. Hence only a discounted path can fail to enter, and then $u=2$ and the path recovers its deduction through its representative in the cell.

Now let the cell be $\{x\}$. Extending either path to $x$ or recovering a deduction via $x$ suffices. Otherwise
\begin{equation}\label{ub:e4}
 (v,x)\text{ is blue}\quad\text{and}\quad(w,x)\text{ is red}.
\end{equation}
Now $x$ represents $v$ in blue and $w$ in red. If both records are discounted, replace the shorter path by the longer, breaking ties arbitrarily, and count the replacement in full. This is an ordinary step since neither path traverses the cell.

Suppose at least one end lies in $U$. By symmetry we may assume $v\in U$ and $w$ is represented for the column. Since $x$ represents $v$ in blue, $(v,w)$ is not blue. If it is red, the red path $v,w,x$ supplies the missing representative for the row.

Suppose then that $(v,w)$ is green. If $w\notin U$, it is absent from the row path by (i), since its red representative is $x$. Append $w$ to this path. If $w\in U$ is an ancestor of $v$, extend the column path along the forest from $w$ to $v$. All added vertices are new by (i). In the remaining case $w\in U$ and $g(w)>g(v)$ by Lemma \ref{fd:ancestor}. If the row is discounted, all its vertices have depth at most $g(v)$. Otherwise $(w,v)$ is also green by the two pairs of distinct representatives, so $w$ is a strict descendant of $v$. In either case we may append $w$ and (i) still holds.

Finally, if $v,w\notin U$, both arcs between them are green by Lemma \ref{fd:ancestor}. For an ordinary column append $v$ to the column path unless it is already there. In that case it was unrepresented for the column, since its blue representative is $x$. By (ii) every vertex outside $U$ on the row path is represented for the row. Hence $w$ is new on this path. Appending it preserves (ii), since $x$ represents $w$ for the row. For a copied column, $w$ lies in column $j$ of $C$ and so is new to the row path. As its cell was processed since the last start, appending $w$ preserves (ii).

Summing the gains yields $\sum_i W_i+|C|\le mm'$, as required.
\end{proof}

We next bound each initial value from below. Let $p=mm'-|C|-\sum_i W_i$ and let $\epsilon_l$ be $m'$ minus the final value of record $l$. At a cell $(i,j)$ of order $u$ let $\alpha_{ij},\beta_{ij}$ be the row and column gains and $\sigma_{ij}=\alpha_{ij}+\beta_{ij}-u$ the \emph{surplus}. Thus $p=\sum_{i,j}\sigma_{ij}+\sum_l\epsilon_l$ with every term nonnegative.

Omitting the subscripts, we have $\alpha,\beta\ge u-1$, so each gain is at most $1+\sigma$. We call $1+\sigma$ the allowance for each record. For row $i$,
\[
 m'-W_i=\sum_{j=d}^m\alpha_{ij}+\epsilon_i
 \le k+\sum_{j=d}^m\sigma_{ij}+\epsilon_i\le k+p.
\]
Let $H=m'-k$ and $J=m'-h$. By this inequality and its reflection,

\begin{equation}\label{ub:e5}
 W_i\ge H-p\quad(i\le h)\quad\text{and}\quad W_j\ge J-p\quad(j\ge d).
\end{equation}
Equality for row $i$ requires a gain of $1+\sigma$ at each step, zero surplus outside the row and final value $m'$ for all other records. The analogous assertion holds for a column. If a row and a column both attain equality, then at their intersection $\alpha=\beta=1+\sigma$, so $\alpha=\beta=u-1$ and $u\ge2$. By the rules of Lemma \ref{ub:l4} neither path can enter this cell. Hence $u=2$ and both records are still discounted. Each earlier step would have increased the corresponding value by at least one and made that record full. Thus the two records must be row $h$ and column $d$.

We shall also use initial paths satisfying the extension rules of Lemma \ref{ub:l4} but not necessarily the restrictions defining the maxima $W_i$. If their values sum to $\sum_i W_i+s$, then \eqref{ub:e5} holds for the new values with $p-s$ in place of $p$. The symbols $W_i$ and $p$ always refer to the original values.

\medskip\noindent\textbf{Root paths without a representative.}
Suppose the end of a discounted row path has no red representative in row $i$ anywhere in $D$. We may count the path in full from the start. Indeed, it can enter every cell of order at least two. In \eqref{ub:e4} the arc $(v,w)$ cannot be red, since $v,w,x$ would supply a red representative. If the column path is discounted, replace the shorter root path by the longer one, replacing the column path in a tie. The new end is represented by $x$ and the other value is unchanged. Thus the sum increases by at least one. This argument works for several such rows at once with the columns unchanged, or when a deduction is restored during the procedure. Thus if $p=0$, the end of every discounted path attaining an initial value has the required representative in $D$.

For row $h$, which we can process first, the path need not be a root path. Suppose its end $v\in U$ has no red representative at depth $h$ in $D$ and has maximum green depth among the vertices of the path in $U$. If the path satisfies (i) and the coordinate conditions, we may count it in full. Only \eqref{ub:e4} with a discounted column needs further consideration. If $w$ has a blue representative at $j$ different from $x$, then $(v,w)$ is green and the preceding extension works by the maximality of $g(v)$. Otherwise $w$ is represented by $x$ or has no such representative anywhere. In either case we may count the column path in full, since it meets no further exceptional row.

\subsection{The contribution of a row}\label{ub:s4}

Let $A_i$ denote row $i$ of $A$, $Y_{i\ell}$ the cell $(i,\ell)$ and $m_{i\ell}=|Y_{i\ell}|$. By \eqref{ub:e2} and \eqref{ub:e3}, row $i$ contributes $|A_i|+g_i-S_i-W_i$ to the count. A cell is \emph{large} if it contains at least two vertices.

Fix $i<h$ and let $X_\ell=Y_{i\ell}$ for $i\le\ell\le h$. Among $X_{i+1},\ldots,X_h$, let $E_i$ count the empty cells and $D_i$ the vertices in excess of one per nonempty cell. Let $B_i=E_i+S_i$ and
\begin{equation}\label{ub:e6}
 \delta_i=g_i+|A_i|+1-(h-i)-S_i-W_i
 =g_i+n_i+1+D_i-B_i-W_i.
\end{equation}
For the central row let $\delta_h=g_h+n_h-W_h$. Thus $|A|+\sum_{i\le h}(g_i-S_i-W_i)=\binom{h-1}{2}+\sum_{i\le h}\delta_i$. We shall bound the last sum by two.

For $i\le h$ with $g_i>0$, choose $y_i$ with largest head among the arcs with tail $i$ in layer $g_i$. When $g_i=0$ use the empty path in place of the root path to $y_i$. Use reflection for $i\ge d$.

If $g_i>0$ and $r_{y_i}<h$, the cell of $y_i$ contributes to $S_i$, since it is unmarked at its head in layer $g_i$ and cannot have been marked earlier. Each head mark $u$ in $(j,i)$ with $j<r_{y_i}$ represents $y_i$ in red. Indeed, $u$ receives red from a vertex $v$ in its layer with the same tail and larger head. If $v\ne y_i$, both $u$ and $v$ are in the same column as $y_i$, and at most one of $(y_i,u),(y_i,v)$ is green by Lemma \ref{fd:ancestor}. Thus $y_i$ reaches $u$ in red, directly or via $v$.

\begin{lemma}\label{ub:l5}
For $i<h$ we have $\delta_i+B_i\le2$.
\begin{enumerate}[label=\textup{(\roman*)},leftmargin=3.2em]
\item At equality the root path to $y_i$ attains $W_i\le g_i$, with $g_i>0$. The vertex $y_i$ sends blue to a vertex in each nonempty $X_\ell$ with $\ell>i$, and red to a different vertex of $A_i$ if $W_i=g_i$.
\item If $\delta_i>0$ and $W_i>g_i$, then $\delta_i=1$ and $B_i=0$. For $W_i\ge g_i+2$ the root path extends through one large cell $Z_0$ of $A_i$ to attain $W_i=g_i+|Z_0|$. Every later cell is a singleton receiving blue from each possible last vertex of this traversal.
\end{enumerate}
\end{lemma}
\begin{proof}
Start with the root path to $y_i$. Consider the nonempty diagonal cell, if any, and then the large cells to its right. Traverse each cell we can enter. If a diagonal singleton blocks entry, then $g_i>0$ and it receives red since $s_{y_i}=i$. Any other obstruction is a pair receiving both red and blue. Either costs one in $n_i+D_i$ and supplies a red representative in row $i$, so at most one obstruction occurs. A traversal also supplies a representative and, off the diagonal, adds one beyond the contribution to $n_i+D_i$. Thus if we traverse $a$ cells, then $W_i\ge g_i+n_i+D_i+a-1$, allowing for a deduction if no cell was tried.

Hence $\delta_i+B_i\le2-a$. If $\delta_i+B_i=2$, then we must have $a=0$ and either a deduction or one failure. A blocked pair receives both colours, and every singleton outside the diagonal must receive blue since green improves the path and red restores the deduction or gives a second representative. This proves (i).

Under the assumptions of (ii), (i) implies $\delta_i+B_i=1$, so $W_i=g_i+n_i+D_i$. If $n_i+D_i\ge2$, exactly one cell was traversed, since a failure alone accounts for at most one. This cell $Z_0$ is large and $W_i=g_i+|Z_0|$. Each later cell is a singleton since $B_i=0$ and no further cell was traversed. From an end in $Z_0$ a red arc to such a singleton is impossible and a green arc would increase $W_i$.
\end{proof}

\subsection{Sums over consecutive rows}\label{ub:s5}

For $i<j\le h$, consider the root path to $y_j$ or a green path in $U\cup F_j^*$ ending in $F_j^*$. Its end $q$, if present, has $s_q=j$, so sends no blue arc to $X_j$. A red arc allows full counting for row $i$, and a green arc allows us to traverse $X_j$. The empty path may start there. Hence for $X_j\ne\varnothing$,
\begin{equation}\label{ub:e7}
 W_i\ge g_j\quad\text{and}\quad W_i\ge g_j+m_{ij}\ \text{ if }\ m_{ij}\ge2.
\end{equation}
The same argument at $F_h^*$ gives $\delta_h\le1$, with equality only if $g_h>0$ and $n_h\le1$.

The following observation will be used in Lemmas \ref{ub:l6} and \ref{ub:l15}. Suppose a root path, possibly empty, can traverse a large cell $Z_0$ in row $i$ starting at $z\in Z_0$. Let $x$ be a vertex farther along this row to which every possible last vertex in $Z_0$ sends a blue arc. Suppose $r_q>i$, $q$ has a blue representative different from $x$ at coordinate $s_x$, and $q$ cannot enter $Z_0$. Then $Z_0=\{z,f\}$, with $f$ representing $q$ in red, and $z,x,q$ is a green path.

Indeed, by Lemma \ref{fd:ancestor}, $q$ cannot send blue to any possible last vertex, so it sends red to each of them. There is at most one such vertex $f$. Since every vertex except the first can be last, $Z_0=\{z,f\}$ and $(q,z)$ is blue. If $(z,x)$ were blue, $z$ and $q$ would have distinct blue representatives at $s_x$, a contradiction. Nor is $(z,x)$ red, as $z,x$ lie in the same row. Finally $(x,q)$ is green by distinct representatives in both colours.

\begin{lemma}\label{ub:l6}
Let $i<j\le h$ and $\delta_i>0$. Suppose that the root path to $y_j$ or a green path in $U\cup F_j^*$ ending in $F_j^*$ has order $b>g_i$ and last vertex $q$. Then $q$ sends a blue arc to each $X_\ell$ with $j<\ell\le h$. If $X_j$ is empty, the root path to $y_i$ attains $W_i\le g_i$. Otherwise $X_j=\{x_j\}$, $(q,x_j)$ is red and $W_i=b=g_i+1$.
\end{lemma}
\begin{proof}
If $X_j$ is empty, Lemma \ref{ub:l5} gives $\delta_i+B_i=2$ and $E_i=1$, so every later cell is nonempty. Thus $W_i\le g_i$ and a red or green arc from $q$ to a later cell would give $W_i\ge b>g_i$. If $X_j$ is nonempty, then $W_i\ge b$ by the argument for \eqref{ub:e7}. If $W_i=g_i+1$, then $b=W_i$, so $X_j=\{x_j\}$ and $(q,x_j)$ is red. This excludes red to later cells, and green would increase $W_i$. All later cells are nonempty since $B_i=0$.

Suppose $W_i\ge g_i+2$. Let $Z_0$ be as in Lemma \ref{ub:l5}(ii). Since $b+|Z_0|>W_i$, the path ending at $q$ cannot enter $Z_0$. Thus $Z_0\ne X_j$ by the argument for \eqref{ub:e7}. If $Z_0$ follows $X_j$, we can first traverse $X_j$ or use a red arc to $X_j$ to exclude red to $Z_0$. Either way we can traverse $Z_0$, a contradiction. Hence $Z_0$ precedes $X_j$ and $X_j=\{x_j\}$. Since $r_q\ge j>i$ and $q$ represents itself in blue at $j$, the preceding observation with $x=x_j$ allows us to append $z,x_j,q$ to the root path to $y_i$. The vertex $f$ represents $q$ in red. If $q\in U$, then $g(q)=b>g_i$, so neither $q$ nor a descendant of $q$ occurs on the root path. The new value is $g_i+3>W_i$, a contradiction.
\end{proof}

We call $i,\ldots,h-1$ a \emph{noncentral suffix} of rows. Its sum is $\sum_{j=i}^{h-1}\delta_j$. For columns the corresponding indices are $j,\ldots,d+1$ in decreasing order. A suffix is positive if its sum is positive.

\begin{lemma}\label{ub:l8}
For each $1\le i\le h$,
\begin{equation}\label{ub:e8}
 \sum_{j=i}^h\delta_j\le2\quad\text{and}\quad \sum_{j=i}^{h-1}\delta_j\le2.
\end{equation}
If $i$ starts the shortest positive noncentral suffix and $g_i>0$, then $r_{y_i}\ge h$. Equality in the second bound requires $\delta_{h-1}>0$ and yields $Y=y_\nu$ with $\nu<h$, $G=g_\nu>g_h$, $r_Y\ge h$ and a blue arc to column $h$ of $A$ outside $F_h^*$. In this case $n_h\le1$ and every green path in $U\cup F_h^*$ ending in $F_h^*$ has order at most $G$.
\end{lemma}

\begin{proof}
If no noncentral suffix is positive, \eqref{ub:e8} follows from $\delta_h\le1$. Consider the shortest positive suffix and the shortest suffix of maximum sum. In either one, say $i,\ldots,h-1$, each nonempty initial segment has positive sum, since otherwise we could delete it. In particular $\delta_i>0$.

We first show how blue arcs from one vertex restrict the later rows. Suppose $a,\nu\le j<h$ and $Y=y_\nu$ in layer $G\ge W_a$ sends blue to $x_\ell\in Y_{a\ell}$ for each $\ell>j$ up to $h$. If $G=W_a$, assume $Y$ has a red representative at $a$ in $U\cup A$ distinct from the $x_\ell$. By \eqref{ub:e7}, $g_\ell\le W_a\le G$. If $g_\ell=G$, equality forces $(y_\ell,x_\ell)$ red. Then $y_\ell,Y$ have distinct red representatives at $a$ and distinct blue representatives at $\ell$. Since both vertices lie in layer $G$, this is impossible. Thus $g_\ell<G$. Also $Y$ sends only red to $A_\ell$. For $v\in A_\ell$ in column $b$, blue is excluded by $x_b$. If $(Y,v)$ were green, we could append $v$ and then either append $x_b$ or use $(v,x_b)$ in red to count the path in full for row $a$, contradicting $W_a\le G$.

Consequently a red representative of $Y$ in $(\ell,\nu)$ with $j<\ell<h$ forces $A_\ell=\varnothing$ and $W_\ell\ge G$, so $\delta_\ell<0$. If $r_Y\ge h$, then $Y$ sends at most one red arc to each such row by Lemma \ref{fd:ancestor}. Thus $|A_\ell|\le1$. In a nonempty row we have $W_\ell\ge G$, and in an empty row $W_\ell\ge g_\ell-1$ by the root path. In both cases $\delta_\ell\le1$ by \eqref{ub:e6}. The same red arc argument gives $n_h\le1$. If $n_h=1$, the arc from $Y$ to the diagonal vertex is red, so we may count the root path to $Y$ in full. Hence $W_h\ge G-1+n_h$ in either case and $\delta_h\le0$. Comparison at $x_h$ bounds the orders of the paths in $U\cup F_h^*$ ending in $F_h^*$ by $W_a\le G$.

By Lemma \ref{ub:l5}, $\delta_i+S_i\le2$. If equality holds, apply the observation with $a=\nu=j=i$ by Lemma \ref{ub:l5}(i). If $r_Y<h$, the sole missing mark is at $r_Y$, so $Y$ has a red representative in $(i+1,i)$, possibly itself. Thus $\delta_{i+1}<0$, contrary to $\delta_i+\delta_{i+1}>0$ since $\delta_i=1$. Hence $r_Y\ge h$ and all later noncentral terms are negative except at most $S_i$ terms of value at most one.

Otherwise $\delta_i=1$ and $S_i=0$, so $r_{y_i}\ge h$ if $g_i>0$. If there is no further positive term before $h$, the noncentral sum is at most one and the whole sum at most two. Otherwise let $\delta_j$ be the next positive term before $h$. We verify the hypotheses above with $\{a,\nu\}=\{i,j\}$ and show that $\delta_j=1$ and $S_\nu=0$.

If $g_j>g_i$, take $(a,\nu)=(i,j)$ by Lemma \ref{ub:l6}, since $W_i=g_j$ requires a red arc to $X_j$. If $\delta_j+B_j=2$ and $Y_{jh}$ is nonempty, Lemma \ref{ub:l5}(i) gives two distinct blue representatives of $Y$ at $h$, one in $Y_{jh}$ and one in $X_h$. Thus $Y_{jh}$ is empty when $\delta_j+B_j=2$, and in either case $\delta_j=1$ and $S_j=0$.

If $g_i\ge g_j$, take $(a,\nu)=(j,i)$. The mark in $(j,i)$ ensures $g_i>0$ and represents $Y$ in red. Its root path can reach order at least $g_j+n_j$ by traversing $F_j^*$ unless blocked by a singleton receiving blue. In that case $g_i$ suffices if $g_i>g_j$. If $g_i=g_j$, then $y_j$ and $Y$ lie in the same layer and have distinct blue representatives at $j$. Thus $(y_j,Y)$ is red, so $y_j$ has the same red representative at $j$ and can enter $F_j^*$ instead. Appending later large cells gives $W_j\ge g_j+n_j+D_j$, strictly if any were appended. By \eqref{ub:e6} positivity forces equality, $\delta_j=1$ and $B_j=0$. 

If we traverse $F_j^*$, the resulting path has order greater than $g_i$. By Lemma \ref{ub:l6} its last vertex sends blue to a vertex in $X_h$. It cannot also send blue to the singleton in $Y_{jh}$, and red is excluded within row $j$. We could therefore append that singleton, a contradiction. Hence $W_j=g_i$ and $Y$ sends blue to every later singleton in row $j$.

Now $S_\nu=0$ makes all terms after $j$ and before $h$ negative. In either application of the observation, the positive terms total at most two and $\delta_h\le0$. If the noncentral sum is two, there is no negative term in the shortest suffix of maximum sum. Thus $\delta_{h-1}>0$ and the observation supplies $Y$.
\end{proof}

\subsection{The minimum initial value}\label{ub:s6}

Let $D_L=\sum_{i<h}\delta_i$ and $\Delta_L=D_L+\delta_h$. Define $\delta_j$ for $j\ge d$, $D_R$ and $\Delta_R$ by reflection. Adding the counts for $A$ and $B$ to \eqref{ub:e2} and using the definition of $p$, we obtain
\begin{equation}\label{ub:e9}
 1=N-mm'-2K(m)=\Delta_L+\Delta_R-T-p.
\end{equation}
By Lemma \ref{ub:l8} and its reflection, $\Delta_L,\Delta_R\le2$. Hence $T+p\le3$. We shall bound $w_L=\min_{i\le h}W_i$ and $w_R=\min_{j\ge d}W_j$ from above. Comparing these bounds with \eqref{ub:e5} and counting the gains at $(h,d)$ together will show that $\Delta_L,\Delta_R>m'-m$.

Let $X=\sum_t x_t$, $Z=\sum_t z_t$. The numbers of missing central marks are $e_L=h-1-X$ and $e_R=k-1-Z$. Let $B_t^*=q_t+P_{0,t}$, $R_t=B_t^*-x_t$ and $R'_t=B_t^*-z_t$. Both differences are nonnegative since each central mark extends to an unmarked crossing arc. As $\sum_tR_t=T+Z$ and $\sum_tR'_t=T+X$,
\begin{equation}\label{ub:e10}
 M_L=1+\sum_tR_t=k+T-e_R\quad\text{and}\quad M_R=1+\sum_tR'_t=h+T-e_L.
\end{equation}
We first bound $w_L$ in terms of $M_L$ and $\Delta_L$.

Suppose $R_t=0$ for some $t\le g_h$. As $R_t\ge P_{0,t}$, the outgoing position at $h$ is used. Hence $q_t=x_t=1$. Let $u=(h,s_u)$ have the head mark and let $w_0=(r_{w_0},h)$ use the outgoing position at $h$. Both extend to the unique unmarked crossing vertex $Q$. Since $s_Q\le s_u<h$ and $r_Q>h$, both extensions have positive length. By the proof of Lemma \ref{ub:l3},
\begin{equation}\label{ub:e11}
 Q\leftrightarrow u\ \text{in red}\quad\text{and}\quad Q\leftrightarrow w_0\ \text{in blue}.
\end{equation}
By the same proof no higher vertex can have a red representative other than $u$ and a blue one other than $w_0$ simultaneously at $h$. Hence at most one of $R_1,\ldots,R_{g_h}$ is zero. By \eqref{ub:e10},
\begin{equation}\label{ub:e12}
 g_h\le M_L,
\end{equation}
with equality only if a triple occurs by layer $M_L$ and $R_t=0$ above $M_L$. We use this triple to extend the path of row $h$.

\begin{lemma}\label{ub:l12}
Suppose that \eqref{ub:e11} holds in layer $t$. If $n_h\ge2$, we may increase the initial value of row $h$ by one, leaving all other initial paths unchanged. If $n_h=1$ and layer $a\ge t$ contains a vertex with head or tail $h$, we may start row $h$ with a path of order $a+2$ counted in full.
\end{lemma}
\begin{proof}
Each $f\in F_h^*$ is joined to $Q$ in green in both directions. Some $b\in\{u,w_0\}$ sends green to $f$, since otherwise $(u,f)$ is blue and $(w_0,f)$ red, leaving no colour between $u,w_0$.

Consider a root path followed by all of $F_h^*$, allowing an empty root path. If $Q$ is absent, insert it after the first diagonal vertex. Otherwise move the last diagonal vertex $f$ just before $Q$ and replace the prefix before $f$ by the root path to $b$. This adds one vertex without repetition since the remaining forest vertices lie above $t$. For $n_h\ge2$ start with a path attaining $W_h$. The new path still ends in $F_h^*$, so Lemma \ref{ub:l4} allows this change.

For $F_h^*=\{f\}$ start with the root path to a vertex $y$ with head or tail $h$ in layer $a$, choosing $b$ for $a=t$. For $a>t$, a vertex $y$ with head $h$ cannot send red to $f$. If it sent blue, its two representatives at $h$ would be $y$ and $f$, contrary to \eqref{ub:e11} and the proof of Lemma \ref{ub:l3}. The argument for a vertex with tail $h$ is the same. Thus $(y,f)$ is green. After the change the end is $Q$ or $y$, with no strict descendant on the path. It sends no blue to column $h$ of $A$ and its red representative at $h$, if present, lies in $U$, since for a later tail $h$ only $u$ is possible by the triple. If absent, the end is in the highest layer of the path, so Subsection \ref{ub:s3} permits full counting.
\end{proof}

Let $v=\max_{x\in V_h}g(x)$ and $\rho=|\{t\le g_h:R_t=0\}|\le1$. Define $B_0=M_L+1-\Delta_L$.

\begin{lemma}\label{ub:l11}
Suppose $\Delta_L\ge0$, and suppose $n_h\le1$ if $\Delta_L=\delta_h=0$. Then
\begin{equation}\label{ub:e14}
 w_L\le B_0=k+\Delta_R-p-e_R.
\end{equation}
If $w_L=B_0<W_h$, we can increase the initial value of row $h$ alone. If $v>B_0$, then $W_h\le B_0$ and we may start this row with a root path of order $v$ counted in full, leaving all other paths unchanged.

If $\delta_h=1$ or $\Delta_L=2$, then $n_h\le1$ and some unmarked crossing vertex $Q_L$ in a layer $G_L$ has a blue representative at $h$ in that layer or in $A\setminus F_h^*$. Moreover,
\begin{equation}\label{ub:e15}
 G_L\in\{g_h,g_h+1\},\quad W_h=G_L-1+n_h\le M_L-1,\quad G_L\le M_L-1+\rho.
\end{equation}
In this case the vertices of $V_h$ in layer $G_L$ have no red representative at $h$ in $U\cup A$ if $n_h=0$, and all have the same one $f_h$ if $F_h^*=\{f_h\}$. If $\rho=1$, then $n_h=0$, $p>0$ and $Q_L$ has no red representative at $h$ in $D$. If $W_h=M_L-1$, then $v=G_L$ and $B_{G_L}^*=1$.
\end{lemma}
\begin{proof}
Equations \eqref{ub:e9} and \eqref{ub:e10} give the expression for $B_0$. Since $g_h-\rho$ of the first $g_h$ terms are positive and $\Delta_L=D_L+g_h+n_h-W_h$, we have
\[
 \sum_{t>g_h}R_t+\sum_{t\le g_h}(R_t-1)_+=M_L-1-g_h+\rho
 = n_h+\rho+D_L-2-(W_h-B_0).
\]

In proving \eqref{ub:e15} we shall also show that $W_h\le B_0$ for $D_L=2$, even if $\Delta_L<2$.
For $\delta_h=1$ take $Y=y_h$, $G=g_h$. For $D_L=2$ take $Y,G$ from Lemma \ref{ub:l8}. These cases are disjoint by \eqref{ub:e8}, and in both $n_h\le1$. If $r_Y=h$ or $Y$ is unmarked, let $Q=Y$. Otherwise extend $Y$ to an unmarked crossing arc $Q$. By maximality of the head the first step decreases the tail. Thus $Q$ shares the blue representative of $Y$ at $h$, either $Y$ itself or a point of $A\setminus F_h^*$. Neither vertex can enter $F_h^*$ by the value of $W_h$ or Lemma \ref{ub:l8}.

Suppose $D_L=2$, so $G>g_h$. We claim that $R_G\ge n_h+\rho$. If $n_h=1$, then $Y$ and $Q$ send red to $f_h$, since their blue representative at $h$ differs from $f_h$. If $R_G=0$, then $Q$ has a red representative at $h$ in layer $G$. Indeed, either $Q=Y$ has head $h$, or $q_G=x_G=1$ and the head mark extends to $Q$. These two red representatives cannot coexist. Either one, together with the blue representative of $Q$, excludes an earlier triple \eqref{ub:e11}. Thus $n_h+\rho\le1$, with $n_h=\rho=0$ if $R_G=0$. This proves the claim. The identity above now gives $W_h\le B_0$. If equality holds, $R_G=n_h+\rho$ and every other summand on the left vanishes.

Now suppose $\delta_h=1$ or $\Delta_L=2$. Let $G_L=G$ and $Q_L=Q$, with $G_R,Q_R$ defined by reflection. If $\delta_h\ne1$, then $\Delta_L=2$ and $D_L\le2$ force $\delta_h=0$ and $D_L=2$. Thus $G>g_h$ and $G-1+n_h\le W_h=g_h+n_h$ imply $G=g_h+1$. Hence $W_h=G-1+n_h$ in both cases.

For $n_h=0$ the assertion on red representatives follows from $W_h<G$. For $n_h=1$ no $x\in V_h$ in layer $G$ can enter $F_h^*$. If $(x,f_h)$ is blue, the blue representatives of $x$ and $Q$ are distinct. Hence $(x,Q)$ is red, as is $(Q,f_h)$. We have $r_Q>h$ and $r_x>h$, since otherwise the red path $x,Q,f_h$ has two vertices of minimum depth. Thus $f_h$ represents $x$ in red.

In either case no head $h$ occurs in layer $G$, so $Q$ is crossing and $R_G=B_G^*\ge1$. Since $G\in\{g_h,g_h+1\}$, exactly $\rho$ of the first $G$ terms vanish. If $\rho=1$, the earlier triple \eqref{ub:e11} excludes a red representative of $Q$ at $h$ even in $C$. Hence $n_h=0$ and we can restore the deduction by Subsection \ref{ub:s3}, giving $p>0$.

Thus $n_h+\rho\le1$ and $M_L-1\ge G-\rho\ge G-1+n_h=W_h$, proving \eqref{ub:e15}. If $W_h=M_L-1$, each positive term through layer $G$ is one and all higher terms vanish. In particular $B_G^*=R_G=1$. A higher vertex in $V_h$ would then require a head $h$ in its layer, giving a longer full path. Thus $v=G$.

To prove \eqref{ub:e14}, it remains to find a row $i<h$ with $W_i\le B_0$ when $W_h>B_0$. In this case $\delta_h\le0$ and $D_L\ne2$, so $0\le\Delta_L\le D_L\le1$. If $D_L=0$, then $\Delta_L=\delta_h=0$ and the identity above gives $n_h+\rho\ge3$, contrary to $n_h\le1$. Thus $D_L=1$ and $g_h+n_h>M_L$.

We claim that $v\le W_h-n_h$. Otherwise $v>W_h-n_h\ge g_h$ and a highest vertex in $V_h$, chosen with head $h$ if possible, cannot enter $F_h^*$. It sends at most one arc of each of red and blue to the cell. If $\rho=1$, the triple \eqref{ub:e11} forbids using both colours. If $R_v=0$ our vertex has head $h$, excluding red and, in the presence of a lower triple, blue as well. Thus $n_h\le 1-\rho+R_v$. But $R_v\le\sum_{t>g_h}R_t\le n_h+\rho-2$, a contradiction.

Since $g_h\le M_L<g_h+n_h$, we have $n_h>0$. For the shortest positive noncentral suffix starting at $i$, Lemma \ref{ub:l8} gives $g_i\le v\le W_h-n_h=g_h+1-\Delta_L\le B_0$. Since $v<W_h$, a path attaining $W_h$ ends in $F_h^*$. Recall that $X_h=Y_{ih}$. If $X_h$ is empty, Lemma \ref{ub:l6} gives $w_L\le W_i\le g_i\le B_0$. Otherwise it gives $X_h=\{x\}$ and $B_0<W_h=W_i=g_i+1$. Hence $g_i=B_0=v$, $n_h=1$ and $(f_h,x)$ is red.

Thus we are done unless $g_i=B_0$. In that case $g_h=M_L$, $v=B_0$ and $W_h=v+n_h$. By \eqref{ub:e12} there is a triple. Layer $v$ contains a vertex with head or tail $h$. Indeed, $v\ge g_h$, and if $v>g_h$, then $R_v=0$ and a vertex of $V_h$ at this layer requires a head $h$. By Lemma \ref{ub:l12} we may increase the initial value of row $h$ alone. If $X_h=\{x\}$, the new path of order $v+2$ ends at a vertex of $U$ sending no blue arc to $x$, by the proof of that lemma. We can append $x$ or count the path in full for row $i$ by a red arc to $x$, since $x$ also represents $f_h$. Both contradict $W_i=v+1$. Thus $X_h$ is empty. This proves \eqref{ub:e14} and the assertion for $w_L=B_0<W_h$.

Finally, suppose that $v>B_0$. The preceding case gave $v\le B_0$ if $W_h>B_0$, so $W_h\le B_0$. If $n_h\ge2$, no vertex of $V_h$ in layer $v$ can enter $F_h^*$. Since it sends at most one red and one blue arc to that cell, $n_h=2$ and it sends a red arc to the cell. Thus its root path can be counted in full in Lemma \ref{ub:l4}, although it does not end in $F_h^*$ as required in the definition of $W_h$.

Suppose $n_h\le1$. Then $v-1\le W_h\le B_0<v$ by the root paths. Hence $v=W_h+1=B_0+1$ and no vertex of $V_h$ in layer $v$ has a red representative at $h$ in $U\cup A$. If $\delta_h=1$, then $W_h\le M_L-1\le B_0=W_h$ by \eqref{ub:e15}. Hence $v=G_L=M_L$ and $\rho=1$. We may use the root path to $Q_L$ in full.

Otherwise $v>g_h$ and $R_v\ge1$ since there is no head $h$ at $v$. For $D_L=2$, equality $W_h=B_0$ forces $v=G$ and $R_v=n_h+\rho$. Since $Q$ has no red representative in $F_h^*$, $n_h=0$. Thus $\rho=1$ and $Q$ has a blue representative at $h$ in $A$.

For $D_L\le1$ we have $1\le R_v\le n_h+\rho+D_L-2\le1$, so $D_L=n_h=\rho=1$. Each highest vertex of $V_h$ sends blue to $f_h$, since neither red nor green is possible. 

In both cases the earlier triple excludes a red representative at $h$ in $C$ for the vertex so obtained. Its root path can therefore be counted in full by Subsection \ref{ub:s3}.
\end{proof}

We now use Lemma \ref{ub:l11} to show that at least one of $\Delta_L,\Delta_R$ is positive. Otherwise \eqref{ub:e9}, $T\ge-1$ and $p\ge0$ force $\Delta_L=\Delta_R=p=0$ and $T=-1$. By the proof of Lemma \ref{ub:l3}, some layer $t$ has $x_t=z_t=q_t=1$ and $P_{0,t}=0$.

To verify the hypothesis on $n_h$, suppose $\delta_h=0$ and $n_h\ge2$. The unmarked crossing vertex in layer $t$ can enter $F_h^*$ since it has a red representative in that layer. Thus $t+n_h\le W_h=g_h+n_h$, so $t\le g_h$. As $R_t=0$, we obtain \eqref{ub:e11}. Lemma \ref{ub:l12} now contradicts $p=0$. The same argument works on the right.

Therefore \eqref{ub:e5} and Lemma \ref{ub:l11} give $H\le w_L\le k$ and $J\le w_R\le h$. Since $m'\ge h+k$, we have $m'=m$, $h=k$ and equality throughout. By the equality case of \eqref{ub:e5}, both minima are central and discounted. But $W_h=B_0\ge v$ by Lemma \ref{ub:l11} and $p=0$, whereas the discounted root path has order $W_h+1\le v$. This proves the claim. By reflection we may assume $\Delta_L>0$.

\subsection{The central marks}\label{ub:s9}
Let $a$ be the last layer containing a crossing vertex, or zero if none exists. We shall need the following consequences of equality $X=h-1$. Throughout this subsection suppose $e_L=0$, so every cell $(h,l)$ with $l<h$ has a head mark.

The $h-1$ marks occur in distinct layers and extend to crossing arcs. No head $h$ occurs above the mark in its cell. Thus $v=a\ge h-1$. For $l<h$, if $y_l\in V_h$ then $r_{y_l}>h$, since $(h,l)$ has a head mark. The mark in $(h,l)$ represents $y_l$ in red by Subsection \ref{ub:s4}. It also represents any crossing vertex with tail $l$ in layer $a$, since the argument only requires the mark to occur no higher than the vertex.

If $n_h\ge2$, then $W_h=a+n_h$. For $a=0$ use the cell alone. Otherwise a crossing vertex in layer $a$ can enter $F_h^*$, since a tail $h$ excludes blue and a smaller tail excludes red.

For $D_L>0$ let $i$ start the shortest positive noncentral suffix. The mark in $(h,i)$ and Lemma \ref{ub:l8} give $g_i>0$, $y_i\in V_h$. 

If $\Delta_L=2$, then $D_L>0$ and Lemma \ref{ub:l11} excludes such red representatives in layer $G_L$. Hence $g_i\le W_h$, $g_i<G_L$ and $G_L=g_h$, since otherwise $y_\nu$ in Lemma \ref{ub:l8} has such a representative.

Suppose next that $\Delta_L=1$ and $\delta_h\le0$. Then $W_h\ge a$ by the marks when $g_h<a$. If $\delta_h<0$ then $D_L=2$, $\delta_h=-1$ and $n_h=0$, by Lemma \ref{ub:l8}. Indeed, the mark for $y_\nu$ above $g_h$ excludes red to $F_h^*$, its blue representative excludes blue, and the lemma precludes a green extension. Thus either $g_h=a$ and $W_h=a+n_h$, or $W_h=a=g_h+1$ and $n_h\le1$.

Still assuming $\Delta_L=1$ and $\delta_h\le0$, suppose $B_a^*=1$. Let $Y$ be the unique unmarked crossing vertex in layer $a$. We claim that $Y$ has a blue representative at $h$ outside the first $a-1$ layers. If $g_h=a$, the arc using the outgoing position at $h$ is $Y$ or extends to $Y$ with a first step in blue. If $g_h<a$ and $n_h=1$, the red representative of $Y$ in $(h,s_Y)$ excludes red to $f_h$, and $W_h=a$ excludes green. Thus $(Y,f_h)$ is blue. Finally, if $g_h<a$ and $n_h=0$, then $\delta_h=-1$ and $D_L=2$. By Lemma \ref{ub:l8}, $g_h<g_\nu\le a=g_h+1$. Extending $y_\nu$ to $Y$ preserves its blue representative as in the proof of \eqref{ub:e15}.

\subsection{Comparing the two minima}\label{ub:s10}

We drop the assumption $e_L=0$. In \eqref{ub:e5} we bounded the gains of row $h$ and column $d$ separately. Their sum at $(h,d)$ is $m_{hd}+\sigma_0$, where $\sigma_0=\sigma_{hd}$. At each of the other $m-2$ steps the gain is at most $1+\sigma$. Since $H+J=2m'-m$,
\begin{equation}\label{ub:e17}
 \lambda=W_h+W_d-H-J-2+p+m_{hd}\ge0.
\end{equation}
Indeed, $\lambda$ is the sum of the unused allowances at these $m-2$ steps, the surpluses outside row $h$ and column $d$, and $\sum_{l\notin\{h,d\}}\epsilon_l$. At a cell of order $u$ the column leaves $1+\sigma-\beta=1+\alpha-u$ unused. We show when this quantity can be made positive.

\begin{lemma}\label{ub:l15}
Let $b$ be the value of column $d$ just after the central step. Here a record is full if it is empty or has the required representative. Consider the condition $b+h-1-i>g_i$ for some $i<h$ with $\delta_i>0$.
\begin{enumerate}[label=\textup{(\roman*)},leftmargin=3.2em]
\item Suppose this condition holds. If column $d$ starts at $W_d$ and is ordinary and full after the central step of Lemma \ref{ub:l4}, we can make it leave a unit unused at a later step. Consequently $b+h-1+p-\sigma_0\ge m'+1$ and $\lambda\ge1$.
\item Suppose each central path is a root path or lies in $U\cup Y_{hd}$ and ends in $(h,d)$. Count column $d$ once if it is full and the above condition holds. Count row $h$ once under the reflected conditions. The number of records counted is at most $\lambda$.
\end{enumerate}
\end{lemma}
\begin{proof}
For (i), process column $d$ without copying a row path to it. If the column leaves a unit unused before row $i$, finish in the same way. Otherwise each of the preceding $h-1-i$ gains after the central step is at least one, so the current column path $P$ has order at least $b+h-1-i>g_i$.

The initial column path avoids $A$. Each vertex of $A$ added to $P$ was the last vertex of a path in some row $r>i$. Its red depth is at least $r$ and its blue representative at $d$ lies in row $r$. Thus $P$ avoids $A_i$ and no vertex of $A$ on $P$ has a blue representative in $(i,d)$. If the last vertex $q$ of $P$ lies in $U$, then $P$ started as a root path and stayed in $U$ with strictly increasing depths. Hence $g(q)\ge |V(P)|$.

Let $u=m_{id}$. It suffices to obtain a row gain $\alpha\ge u$, since $1+\sigma-\beta=1+\alpha-u$. This holds for $u=0$. For $u\ge2$ a full row can enter the cell, and a discounted row can use a copy of the extended column path since $W_i\le g_i<|V(P)|$.

Let $(i,d)=\{x\}$. First suppose $W_i\le |V(P)|$. If $P$ can enter, copy the extended path to the row. We are also done if the row can enter or recover its deduction. Otherwise \eqref{ub:e4} holds with $w=q$. If the row ends at $v\in U$, then $g(v)\le W_i$ for a full row since the root path to $v$ is admissible, and $g(v)\le g_i$ for a discounted row. Thus if $q\in U$, it is not a strict ancestor of $v$. As in Lemma \ref{ub:l4}, we may append $q$ to the row path or recover its deduction. If $v\in A$, then $(q,v)$ is green by distinct representatives in both colours. Since $x$ represents $v$ in blue, $v$ does not lie on $P$. Use $P$ followed by $v$ for the row.

Finally, suppose $W_i>|V(P)|>g_i$. By Lemma \ref{ub:l5}(ii), $W_i=g_i+|Z_0|$ for a large cell $Z_0$ of $A_i$. Row $i$ has yet to be processed, so we may choose any possible last vertex in $Z_0$. If one sends green to $x$, append $x$. Otherwise all send blue to $x$. If $P$ can enter $Z_0$, use $P$ followed by $Z_0$ for the row. Since $P$ avoids $A_i$, the gain is $|V(P)|-g_i\ge1$.

Otherwise $r_q>i$ and $q$ has a blue representative at $d$ different from $x$. By the observation before Lemma \ref{ub:l6}, $Z_0=\{z,f\}$ and we may append $z,x,q$ to the root path to $y_i$. The vertices $z,x$ represent themselves in row $i$ and $f$ represents $q$. If $q\in U$, then $g(q)\ge |V(P)|>g_i$, so neither $q$ nor a descendant occurs on the root path. The new order is $g_i+3=W_i+1$.

In each case we can finish column $d$ without copying a row path to it. In the ordinary steps with both ends outside $U$ in \eqref{ub:e4}, we append the row end to the column path, since its blue representative is in the current cell. Thus for $r<h$ a path of row $r$ ending in $B$ or in $(h,d)$ can only have acquired this end from a path ending in $U$ or by the preceding exchange. In either case all its vertices outside $U$ are represented for the row. Hence we may continue with the other columns by Lemma \ref{ub:l4}. Thus $m'=b+\sum_{r<h}\beta_{rd}+\epsilon_d\le b+h-2+p-\sigma_0$, and $\lambda\ge1$ by \eqref{ub:e17}.

For (ii), both central records may be treated as ordinary, since outside $U$ they use only vertices of $(h,d)$, each representing itself. Column $d$ now meets only rows $i<h$ and row $h$ meets only columns $j>d$. We may thus make the two choices independently, using reflection for row $h$. Outside $U$, the remaining row paths use only $A$ and column $d$ of $C$, the remaining column paths only $B$ and row $h$ of $C$. Thus they avoid the remaining rectangle and can meet outside $U$ only in $(h,d)$. As shown above, if a row path ends there, all its vertices outside $U$ are represented for the row. Hence condition (ii) in the proof of Lemma \ref{ub:l4} holds with all columns ordinary, and we may restart. Each counted record leaves a unit unused at a different step, proving (ii) by \eqref{ub:e17}.
\end{proof}
We now use column $d$ to bound the initial value of each row in terms of $J=m'-h$.
\begin{lemma}\label{ub:transfer}
Suppose column $d$ can start at $W_d$ with the empty path or a path whose end has the required blue representative. Then $W_i\ge J-p$ for every row. More precisely, $W_i+p\ge H+1$ if $(i,d)$ is empty and $W_i+p\ge m'-i$ otherwise. Equality in the latter bound requires a singleton which the column path cannot enter.

At $(h,d)$ row $h$ can gain at least $m_{hd}$ if $W_d>W_h$. If $W_d=W_h$ and both paths start in full, both can gain at least $m_{hd}$.

Suppose $W_h=J-p$. Then either $m_{hd}=0$ and $k=h+1$, or $m_{hd}=1$ and the two paths cannot start in full at the same value. If $m_{hd}=1$ and $W_d>W_h$, or $m_{hd}=0$ and $W_d=W_h+1$, then $W_d+h-1-l\le g_l$ for every $l<h$ with $\delta_l>0$.
\end{lemma}
\begin{proof}
An empty cell $(i,d)$ leaves row $i$ at most $k-1$ gains, so $m'\le W_i+k-1+p$. Suppose $u=m_{id}\ge1$. Process column $d$ first by ordinary extensions. Just before row $i$, let $P$ be the column path and $b_i$ its order. Of the $i$ remaining steps, the first leaves $1+\alpha-u$ unused. Thus
\[
 m'\le b_i+i+p-(1+\alpha-u).
\]
If $b_i<W_i$, then $W_i+p>m'-i$. If $b_i\ge W_i$ and $P$ can enter the cell, copy the extended path to the row. Then $\alpha=b_i+u-W_i$ and again $W_i+p>m'-i$.

It remains to consider a singleton $\{x\}$ with $(w,x)$ red, where $w$ is the last vertex of $P$. It suffices to obtain $\alpha\ge b_i-W_i$, which is immediate for $b_i=W_i$.

Suppose $b_i>W_i$. Use $P$ for row $i$ as well, leaving column $d$ unchanged. Since $x$ represents $w$ in red, this gives $\alpha=b_i-W_i$ and $\beta=0$. Finish column $d$ first. If $w\in U$, then $P$ lies in $U$. If $w\in A\cup C$, it lies on no other initial column path. Thus condition (ii) in the proof of Lemma \ref{ub:l4} needs further consideration only if $w\in B$. In this case $P$ is still the initial path of column $d$, so all its vertices outside $U$ lie in $F_d^*$.

Continue without copying to row $i$. Every vertex subsequently added to it outside $U$ is represented for the row. We check directly the only use of (ii). Suppose at a later singleton $\{y\}$ we would append a column end $f$ already on this row path. Then $(f,y)$ is red, so $f$ was not represented for the row and belongs to $F_d^*$. Now $(f,x)$ cannot be red by uniqueness of the red representative in row $i$, or blue since $s_f=s_x=d$. Append $x$ to the column path ending at $f$. The vertex $x$ is new since every vertex of $C$ already on that column path has red depth greater than $i$. As $x,y$ are in the same row, $(x,y)$ is not red. If $(x,y)$ is blue, then $y$ represents $x$ for the column and the column remains ordinary. If $(x,y)$ is green, append $y$ as well and treat the column as copied, since the path now ends in the cell just processed. The path now ends in its own column at the cell just processed, so we may treat the column as copied. The same $f$ cannot recur in this argument, as $y$ is its unique red representative in row $i$.

Since $H+1\ge J$ and $m'-i\ge J$, this proves $W_i+p\ge J$. At $(h,d)$ the same choices give $\alpha\ge m_{hd}$ if $W_d>W_h$.

Now suppose $W_d=W_h$ and both paths start in full. If the cell is empty there is nothing to prove. If the column path can enter it, copy its extension to the row. Otherwise we have a singleton $\{x\}$ with $(w,x)$ red. If the row path enters the cell, copy the extended path to the column. Otherwise \eqref{ub:e4} holds. Let $v$ be the last vertex of the row path. Then $(v,w)$ is green by distinct representatives. This is still true if the row starts with a root path whose end has no red representative anywhere in $D$, since a red path $v,w,x$ would provide one.

The vertices $v,w$ cannot both lie in $U$, for then they would be ends of root paths of the same order and hence in the same layer. If $v\in F_h^*$, then $(w,v)$ is also green. Use $P$ followed by $v$ for both records. The vertex $v$ is represented by $x$ for column $d$ and lies on no other initial column path. If $v\in U$, then $w\in F_d^*$. Use the row path followed by $w$ for both records. Its only vertex outside $U$ is $w$, represented by $x$ for the row. In either case (i) and (ii) hold, so we can continue with both records ordinary.

Finally suppose $W_h=J-p$. An empty central cell requires $k=h+1$, and a nonempty one must be a singleton. In the latter case equal full starts would allow a gain of one for the row and make the bound strict.

For $m_{hd}=1$ and $W_d>W_h$, using the column path for both records gives $\sigma_0=W_d-W_h-1$. For $m_{hd}=0$ and $W_d=W_h+1$ we have $\sigma_0=0$. In either case column $d$ is unchanged and $W_d+h-1+p-\sigma_0=m'$. If $W_d+h-1-l>g_l$ for some $l<h$ with $\delta_l>0$, the construction in the proof of Lemma \ref{ub:l15}(i) leaves a unit unused in column $d$. It involves only this column and the unchanged rows of index less than $h$. We can then proceed to the other columns, dealing with any repetition in row $h$ as above. Hence $W_d+h-1+p-\sigma_0\ge m'+1$, a contradiction.
\end{proof}

For later use, the central row in Lemma \ref{ub:transfer} may instead start with the full root path of order $v$ in Lemma \ref{ub:l11}. The same proof works with $v$ in place of $W_h$ and $p'=p-(v-W_h)$ in place of $p$.

For an empty cell we need no assumption on column $d$. If $(l,d)$ is empty and $W_l=J-p$, then $J=W_l+p\ge H+1$, so $k=h+1$ and row $l$ needs $1+\sigma$ at every other step. Thus no other initial value can be increased alone. Moreover $w_R>J-p$ if $l<h$ or row $l$ starts in full. Indeed, a column of value $J-p$ needs $1+\sigma$ at each step by \eqref{ub:e5}. It cannot be column $d$. At its intersection with row $l$ both paths would still be discounted. This is impossible if row $l$ starts in full, or if $l<h$, since in the latter case the column has already gained in row $h$.

\begin{lemma}\label{ub:off}
Let $\Delta_L>0$. If column $d$ starts as in Lemma \ref{ub:transfer}, then $J-p\le w_L\le B_0$. In this case equality $W_l=J-p$ requires $l=h$ and either $D_L\le0$ or $W_h<v\le B_0$. Regardless of the initial path of column $d$, we have $\Delta_R>m'-m+e_R$.
\end{lemma}
\begin{proof}
Under the hypothesis of Lemma \ref{ub:transfer}, that lemma and \eqref{ub:e14} yield $J-p\le w_L\le B_0$, whence $\Delta_R\ge m'-m+e_R$. Suppose $W_l=J-p$. We show that $l<h$ is impossible, as is $l=h$ with $D_L>0$ and either $W_h\ge v$ or $v>B_0$.

Let $G=W_l$ if $l<h$ and $G=\max\{W_h,v\}$ if $l=h$. In the latter case the row starts in full. Indeed, for $W_h\ge v$ a discounted root path would have order $W_h+1>v$, and for $v>B_0$ we use Lemma \ref{ub:l11}. Thus $G=J-p'$ and $W_d\ge G$ by \eqref{ub:e5}, where $p'=p-(G-W_l)$.

We claim that $(l,d)$ is empty. For $l<h$ this follows from Lemma \ref{ub:transfer} since $m'-l>J$. For $l=h$, Lemma \ref{ub:l8} gives $g_i\le v\le G$ at the start $i$ of the shortest positive noncentral suffix. If the cell were nonempty, Lemma \ref{ub:transfer} with $p'$ would exclude equal full starts. Thus $W_d>G$ and the last assertion of that lemma gives $g_i\ge W_d>G$, a contradiction.

The observation following Lemma \ref{ub:transfer}, with $G$ and $p'$, gives $k=h+1$ and $w_R>G$. With the original paths, the same observation prevents any increase in a single initial value other than $W_l$.

To bound $w_R$ with the original $p$, we first exclude the exception in Lemma \ref{ub:l11} on the right. Suppose $\Delta_R=\delta_d=0$ and $n_d\ge2$. As $\Delta_R\ge m'-m+e_R$, we have $m'=m$ and $e_R=0$. By reflection in Subsection \ref{ub:s9} and \eqref{ub:e12},
\[
 h=k-1\le a=g_d<M_R=h+\Delta_L-1-p-e_L,
\]
since equality at $M_R$ would yield the reflected triple \eqref{ub:e11} and allow us to increase $W_d$ by Lemma \ref{ub:l12}. Thus $\Delta_L=2$. But Lemma \ref{ub:transfer} and \eqref{ub:e15} yield $k-p\le W_h\le G_L\le a<M_R=k-p-e_L$, a contradiction.

We may now apply Lemma \ref{ub:l11} on the right to obtain
\[
 G+1\le w_R\le h+\Delta_L-p-e_L\le k+1-p\le G+1.
\]
Thus $\Delta_L=2$ and $G=k-p$. Since $G\ge J-p=k+m'-m-p$, we have $m'=m$ and $p'=p$. By Lemma \ref{ub:l11} on the right, $W_d>w_R$ or $a>w_R$ would allow us to increase $W_d$ alone. It follows that $W_d=w_R=G+1\ge a$. If $l=h$, Lemma \ref{ub:transfer} yields $g_i\ge W_d>G$, a contradiction.

It remains to consider $l<h$. Here we have $W_h\le G_L\le a\le W_d$, and if $W_h=W_d$, then $n_h=1$ and the root path to $Q_L$ attains $W_h$ in full by \eqref{ub:e15}. Hence row $h$ can gain $m_{hd}$ or more by Lemma \ref{ub:transfer}. Column $d$ leaves a unit unused both here and at $(l,d)$. Thus $m'\le W_d+h+p-2=m'-1$, a contradiction.

We now remove the assumption on column $d$. Suppose $\Delta_R\le m'-m+e_R$, so $B_0\le J-p$. If $W_d<v$, then $v>W_d\ge J-p\ge B_0$. Lemma \ref{ub:l11} raises row $h$ from $W_h\le B_0$ to $v$, so \eqref{ub:e5} gives $W_d\ge J-p+v-W_h\ge v$. Thus $W_d\ge v$ and column $d$ starts in full, since a discounted end would be a crossing vertex above $v$. The first part now gives $W_h=w_L=B_0=J-p$. As $W_h<v\le B_0$ is impossible, $D_L\le0$. Thus $\Delta_L=\delta_h=1$, and \eqref{ub:e15} gives $W_h\le M_L-1<B_0$, again a contradiction.
\end{proof}

\subsection{The two central paths}\label{ub:s12}

By Lemma \ref{ub:off}, $\Delta_R>m'-m+e_R\ge0$. Applying the same lemma after reflection and using \eqref{ub:e8}, we have
\[
 m'-m+e_L<\Delta_L\le2\quad\text{and}\quad m'-m+e_R<\Delta_R\le2.
\]
In particular $m'\le m+1$, with equality only if $\Delta_L=\Delta_R=2$ and $e_L=e_R=0$. Also, $\Delta_L=1$ implies $m'=m$ and $e_L=0$.

Our aim is to start row $h$ and column $d$ with root paths ending in the last crossing layer $a$. Note that $a>0$ by Lemma \ref{ub:l11} if $\Delta_L=2$ or $\delta_h=1$. Otherwise $\Delta_L=1$ and $D_L>0$, so $a\ge h-1>0$ by Subsection \ref{ub:s9}.

We first consider the layers below a crossing vertex. Here we use the rule for choosing the green forest in Subsection \ref{ub:s2}.

\begin{lemma}\label{ub:three}
Let $1\le t\le\min\{g_h,g_d\}$. Suppose that a crossing vertex $Y$ above layer $t$ has representatives at red depth $d$ and blue coordinate $h$ outside the first $t$ layers. Then $R_t,R'_t\ge1$. If $B_t^*=1$, layer $t$ contains exactly one crossing vertex, and it lies in $(d,h)$.

Suppose further that $B_t^*=1$ and that either $t=1$ or $B_{t-1}^*=2$ with $x_{t-1}=z_{t-1}=1$. Then $Y\in(d,h)$. If $Y$ also has representatives outside $U$ at red depth $h$ and blue coordinate $d$, then $g_l<t$ for every $l<h$ with $S_l=0$ and a head mark in $(h,l)$. The reflected assertion also holds.
\end{lemma}
\begin{proof}
Since $x_t,z_t\le1$, we need only consider $B_t^*\le1$. If $q_t=0$, the outgoing position at $h$ and the incoming position at $d$ are both unused, so $P_{0,t}\ge2$. Thus $q_t=1$ and $P_{0,t}=0$. Let $V$ be the unique unmarked crossing vertex. Each arc using one of these positions is $V$ or extends to $V$. Hence the two arcs represent $V$ at blue coordinate $h$ and red depth $d$, respectively. Hence $V$ and $Y$ are joined in green in both directions.

If neither of the two arcs using these positions lies in $(d,h)$, the two arcs and $V$ form the triple in the proof of Lemma \ref{ub:l3} with $b=d$ and $e=h$, contrary to the existence of $Y$. A vertex in $(d,h)$ in layer $t$ is also joined to $Y$ in green in both directions, so it must be $V$ by Lemma \ref{fd:unique-min}. No other crossing arc or central mark can extend to $(d,h)$, since each step increases the head or decreases the tail. Thus $V$ is the only crossing vertex in layer $t$ and $R_t=R'_t=1$.

Under the additional hypothesis we claim that $Y$ was eligible in round $t$. Indeed, $V$ and $Y$ belonged to the same source component at the start of this round. If $Y$ was ineligible, then $t>1$ and no vertex in layer $t-1$ sends green to $Y$. In particular, no such vertex lies in $(d,h)$, since its representatives in both colours would differ from those of $Y$.

If an arc $u$ uses the incoming position at $d$ in layer $t-1$, then $s_u<h$. Since $u$ represents itself in red at $d$, it sends blue to $Y$ and has the same blue representative at $h$. If $u$ were marked, it would extend to an unmarked arc $Q$ with red representative $u$ and $s_Q\le s_u<h$. Thus $Q$ also sends blue to $Y$. Both $Q$ and $u$ now have representatives different from those of $V$ in both colours, so $Q,V,u$ is a green path with two vertices of minimum depth, a contradiction.

Thus the arc using this position, if any, is unmarked. By symmetry an arc using the outgoing position at $h$ is unmarked and has the red representative of $Y$ at $d$. If both positions were used, the two arcs would have distinct representatives in both colours, which is impossible in one layer. Hence $P_{0,t-1}\ge1$. The two central marks and $B_{t-1}^*=2$ imply $q_{t-1}=P_{0,t-1}=1$. Both marks extend to the same unmarked crossing arc, with head greater than $d$ and tail less than $h$. Thus neither position is used, contradicting $P_{0,t-1}=1$.

Hence $Y$ was eligible. Since $V$ was chosen, the first rule in Subsection \ref{ub:s2} implies $Y\in(d,h)$. By the second, if $Y$ has the two additional representatives, so does $V$. Suppose this is the case and $g_l\ge t$ for some $l$ as in the statement. Each $(r,l)$ with $l<r\le h$ has a head mark. Hence $y_l$ is crossing and these marks represent it in red by Subsection \ref{ub:s4}. Since $V$ is the only crossing vertex in layer $t$ and $s_V=h$, we have $g_l>t$.

Let $w$ use the outgoing position at $l$ in layer $t$. Such a vertex exists since $P_{0,t}=0$. Then $r_w\le h$ and $w$ has no head mark. At depth $r_w$ the red representative of $y_l$ is the marked vertex, different from $w$. Since $s_w=s_{y_l}=l$, the arc $(w,y_l)$ is green. At depth $h$ the red representative of $y_l$ lies in $U$, while those of $V,Y$ lie outside $U$. Hence neither arc from $y_l$ to $V,Y$ is red. At most one is blue since $l<h=s_V=s_Y$. Thus either $w,y_l,V$ or $w,y_l,Y,V$ is a green path with two vertices of minimum depth $t$, a contradiction.
\end{proof}

If $D_L>0$, let $i$ start the shortest positive noncentral suffix on the left. Then $g_i\le\max\{a,W_h\}$. Indeed, if $g_i>a$, Lemma \ref{ub:l8} gives $r_{y_i}\ge h$, so $r_{y_i}=h$ by the choice of $a$. For $n_h\ge2$, Lemma \ref{ub:l11} implies $\Delta_L=1$, and Subsection \ref{ub:s9} excludes this equality. Thus $n_h\le1$ and the root path to $y_i$ counts in full for row $h$. Define $j$ by reflection if $D_R>0$.

\begin{lemma}\label{ub:joint}
Row $h$ and column $d$ admit root paths of order $a$ attaining $W_h$ and $W_d$, respectively. The paths may coincide.

If $\Delta_L=1$ and $\delta_h\le0$, then $g_h\ge a-1$. Otherwise $g_h\ge G_L-1$ and $G_L\in\{a-1,a\}$. When $G_L=a-1$, we have $W_h=a-1$, $n_h=1$ and $e_L>0$, and every crossing vertex in layer $a$ sends blue to $f_h$. The reflected assertions also hold.
\end{lemma}
\begin{proof}
Suppose $\Delta_L=2$ or $\delta_h=1$. By Lemma \ref{ub:l11}, $n_h\le1$, so any root path to a crossing vertex in layer $a$ has value at least $a-1$. Thus $a-1\le W_h\le G_L\le a$ and $g_h\ge G_L-1\ge a-2$ by \eqref{ub:e15}. If $G_L=a$, the root path to $Q_L$ attains $W_h$ by Lemma \ref{ub:l11}. Otherwise $W_h=G_L=a-1$ and $n_h=1$. Each crossing vertex in layer $a$ sends blue to $f_h$, since red or green would increase $W_h$. Its root path attains $W_h$ with a deduction. As $g_h<a$, its tail is less than $h$. Hence $e_L>0$, for otherwise the mark in Subsection \ref{ub:s9} would allow full counting.

If $\Delta_L=1$ and $\delta_h\le0$, then $g_h\ge a-1$ and $W_h\ge a$ by Subsection \ref{ub:s9}. For $W_h=a$ a full root path exists by definition if $n_h=0$, and by the marks if $n_h>0$, since then $g_h<a$.

It remains to show that $\max\{W_h,W_d\}\le a$. By symmetry, suppose $W_d>a$. The preceding argument on the right and Subsection \ref{ub:s9} yield
\[
 \Delta_R=1,\quad m'=m,\quad e_R=0,\quad g_d=a\quad\text{and}\quad W_d=a+n_d.
\]
Thus $n_d>0$, $\delta_d=0$ and $D_R=1$. Column $d$ starts in full and $g_j\le a$ since $y_j$ is crossing.

First suppose $\Delta_L=1$ and $\delta_h\le0$. Then $D_L>0$ and $e_L=e_R=0$. By Subsection \ref{ub:s9}, $g_i\le a$ and the maximum depth in each of $V_h,V_d$ is $a$. Both paths start in full at values at least $a$, so Lemma \ref{ub:off} excludes equality in either lower bound. Since $J=k$ and $H=h$,
\[
 w_L=k+1-p=M_L\quad\text{and}\quad w_R=h+1-p=M_R.
\]
If $W_h>w_L$, Lemma \ref{ub:l11} allows us to increase $W_h$ alone, reducing $p$ by at least one. The two unchanged minima sum to $H+J-2(p-1)$, so both must attain equality in \eqref{ub:e5} with the new value of $p$. Only row $h$ can then attain the minimum, a contradiction. Thus $W_h=w_L$ and, by symmetry, $W_d=w_R$.

If $h\ne k$, then $|h-k|=1$ and one central record attains equality in \eqref{ub:e5}. Keep it ordinary at $(h,d)$. It gains at least one, so its value exceeds $a\ge g_i,g_j$. Lemma \ref{ub:l15}(i) or its reflection now leaves a unit unused later, contradicting equality. Thus $h=k$ and $W_h=W_d$.

By Lemma \ref{ub:transfer}, both records can gain at least $m_{hd}$ at $(h,d)$, so $p\ge m_{hd}$. Hence $\lambda=m_{hd}-p=0$ by \eqref{ub:e17}, regardless of the extension chosen. But an ordinary extension leaves column $d$ full at a value at least $W_d>a\ge g_i$, so $\lambda\ge1$ by Lemma \ref{ub:l15}(i), a contradiction.

We may now assume that $\Delta_L=2$ or $\delta_h=1$. By Lemma \ref{ub:transfer} and \eqref{ub:e15},
\[
 k-p\le W_h\le M_L-1=k+\Delta_L-1-p.
\]
Suppose $W_h<M_L-1$. Then $\Delta_L=2$ and $W_h=k-p$. Hence $D_L>0$ and $g_i\le a$. By Lemma \ref{ub:off}, $v>W_h$. A vertex with head $h$ would count in full, so a highest vertex in $V_h$ is crossing and $a=v=W_h+1$. Since $W_d>a\ge g_i$, Lemma \ref{ub:transfer} excludes a singleton at $(h,d)$. Thus $m_{hd}=0$ and $k=h+1$. Now $g_d=a=k+1-p\ge h+2-p-e_L=M_R$. Equality holds by the reflection of \eqref{ub:e12}. The resulting triple and Lemma \ref{ub:l12} allow us to increase $W_d$, contrary to the observation following Lemma \ref{ub:transfer}.

Thus $W_h=M_L-1$. By Lemma \ref{ub:l11}, $G_L\le a\le v=G_L$, $B_a^*=1$ and $g_h\ge a-1$. The unmarked crossing vertex $Y=Q_L$ has representatives outside the first $a-1$ layers, in blue at $h$ by Lemma \ref{ub:l11} and in red at $d$ by the incoming position. Thus $R_t,R'_t\ge1$ for $t<a$ by Lemma \ref{ub:three}. Since $x_a=0$, we have $R_a=1$ and $a\le\sum_tR_t=W_h\le a$. Hence $R_t=1$ for $t\le a$ and $z_t\le x_t$ for $t<a$. No central mark occurs above $a$, so
\[
 a=W_h=k+\Delta_L-1-p\quad\text{and}\quad k-1=Z\le X+z_a\le\min\{h,a\}-1+z_a.
\]
Thus $p\le\Delta_L-1+z_a$. By \eqref{ub:e15}, $n_h=1$ and $f_h$ represents $Y$ in red.

We claim that $r_Y>d$. If $z_a=1$, the marked vertex lies in a cell $(r,d)$ with $r>d$ and extends to $Y$, so $r_Y\ge r>d$. Otherwise $h\ge k$. Since the root path to $Y$ attains $W_h$ in full, Lemma \ref{ub:off} by reflection yields $W_j\ge h+1-p\ge a$. Since $W_d>a$, a path attaining $W_d$ ends in $F_d^*$. If $g_j<a$, Lemma \ref{ub:l6} by reflection gives $W_j\le g_j$ or $W_d=g_j+1$. Both are impossible. Thus $g_j=a$. By the mark in $(j,d)$, $y_j$ is crossing. Its extension to $Y$ yields $r_Y\ge j>d$.

Thus $y_d$ extends to $Y$ with a first step in red. By the proof of Lemma \ref{ub:l3}, the arcs between $y_d$ and $Y$ are both red, so $y_d$ represents $Y$ at depth $d$. Since $e_R=0$, the mark in $(r_Y,d)$ represents $Y$ in blue at $d$ by Subsection \ref{ub:s9}. These representatives and $f_h$ show that $Y$ is joined in green in both directions to every vertex of $F_d^*$ and of the central cell.

We claim that no other vertex in layer $a$ can enter $F_d^*$. Otherwise append $F_d^*$ and then $Y$ to its root path. We can start column $d$ at $W_d+1$ in Lemma \ref{ub:l4}. The mark in $(r_Y,d)$ represents $Y$ in blue, the vertices outside $U$ lie in $F_d^*$ and represent themselves, and no strict descendant of $Y$ occurs. If $m_{hd}>0$, traverse the central cell and use the resulting path of order $a+n_d+1+m_{hd}$ for both records. Comparing with $W_h+W_d=2a+n_d$ gives $p\ge n_d+2+m_{hd}>2$, contrary to $p\le\Delta_L-1+z_a$. 

Thus $m_{hd}=0$. Increasing $W_d$ reduces $p$ by one and row $h$ loses a step at $(h,d)$. Thus $a=W_h\ge H+1-(p-1)=h+2-p$. Since $a=k+\Delta_L-1-p$, we obtain $\Delta_L=2$ and $k=h+1$. Thus $a=J-(p-1)$. Since row $h$ starts in full at $Y$, the observation following Lemma \ref{ub:transfer} puts every column above $a$. Since $W_d>a$ originally, $w_R>a\ge a-e_L=M_R$, contrary to Lemma \ref{ub:l11} on the right. This proves the claim.

If $z_a=1$, then $R'_a=0$ and $g_d=a$. By the reflected proof of Lemma \ref{ub:l12}, a vertex of the triple other than $Y$ could enter $F_d^*$, contrary to the claim. Hence $z_a=0$ and $p\le\Delta_L-1$. Since $y_d$ cannot send red to $F_d^*$ and sends at most one blue arc to it, $F_d^*=\{f_d\}$ and $(y_d,f_d)$ is blue.

We next show that $h\ge a$. Otherwise $k\le h<a\le k+1$, so $h=k=a-1$ and $a-2=Z\le X\le h-1=a-2$. As $z_t\le x_t$ for all $t$, the two marks first fail together at some $t<a$. We have $B_t^*=1$ and $B_s^*=2$ for $s<t$ since $R_s=1$ through layer $a$. Now $t\le a-1\le\min\{g_h,g_d\}$, so Lemma \ref{ub:three} gives $r_Y=d$, a contradiction.

Suppose $m_{hd}>0$. The red path $y_d,Y,f_h$ and the blue arc $(y_d,f_d)$ force all arcs from $y_d$ to the central cell to be green. For row $h$, follow the root path to $Y$ and traverse the cell. For column $d$, follow the root path to $y_d$, traverse the cell and append $Y,f_d$. No vertex repeats since $y_d$ and $Y$ are distinct vertices in layer $a$. The column path has order $a+m_{hd}+2$, so the gain over $W_d=a+1$ is $m_{hd}+1$. The column ends at $f_d$, which represents itself, and the only vertices of $C$ used by either path lie in $(h,d)$. The row ends there, away from all other initial column paths. Thus we can continue by Lemma \ref{ub:l4}. The two gains give $\sigma_0=m_{hd}+1>p$, a contradiction.

Finally, if $m_{hd}=0$, then \eqref{ub:e17} and $a=k+\Delta_L-1-p$ yield $0\le\lambda=a-h+\Delta_L-2\le0$. Thus $\Delta_L=2$ and $i$ exists. For column $d$ take the root path to $Y$ followed by $f_d$. It attains $W_d=a+1$ and is unchanged at $(h,d)$. Since $W_d>g_i$, Lemma \ref{ub:l15}(i) gives $\lambda\ge1$, a contradiction.
\end{proof}

\subsection{A joint bound for the two paths}\label{ub:jointbound}

\begin{proof}[Proof of Theorem \ref{thm:upper}]
Recall that $N=mm'+2K(m)+1$. Let $\eta=4-\Delta_L-\Delta_R$. By \eqref{ub:e9}, $T+p=3-\eta$. Choose any two root paths as in Lemma \ref{ub:joint}. Their ends may vary, but their values are fixed.

Both paths have order $a$, so $\ell=2a-W_h-W_d$ counts the deductions. If either path can enter $(h,d)$, traverse the cell and use the resulting path for both records. Otherwise follow Lemma \ref{ub:l4}, restoring a deduction only upon obtaining a representative. The two ends lie in the same layer, so no green arc joins them. Thus without entry any gain restores a deduction, possibly after replacing one root path by the other.

Let $f$ be the number of central records counted in full after this step. We claim that
\begin{equation}\label{ub:weight}
 2-\ell+m_{hd}-p\le f\le\lambda+e_L+e_R+\eta.
\end{equation}
If a path enters the cell, both new values are $a+m_{hd}$. Thus $f=2$ and $p\ge\sigma_0=m_{hd}+\ell$. Otherwise $f=2-\ell+m_{hd}+\sigma_0$. This proves the lower bound.

For the upper bound, both paths are root paths or both end in $(h,d)$ and lie in $U\cup Y_{hd}$. Thus we can use Lemma \ref{ub:l15}(ii). If column $d$ is full, $\Delta_L=2$ and $e_L=0$, then $D_L>0$ and $g_i<G_L\le a$ by Subsection \ref{ub:s9}. Its value is at least $a$, so the lemma counts this column. If column $d$ is full but is not counted, then $e_L+2-\Delta_L\ge1$. By reflection the corresponding bound for row $h$ is $e_R+2-\Delta_R$. At most $\lambda$ records are counted, proving \eqref{ub:weight}.

Combining \eqref{ub:weight} with \eqref{ub:e10} and \eqref{ub:e17}, we obtain
\begin{equation}\label{ub:e22}
 \sum_t(R_t+R'_t)+\eta+2(m'-m)\le2a.
\end{equation}
Indeed $\sum_t(R_t+R'_t)=m-2+2T-e_L-e_R$, $T=3-\eta-p$ and $W_h+W_d=2a-\ell$. The difference between the bounds in \eqref{ub:weight} is therefore the same as in \eqref{ub:e22} and is independent of the two root paths. Equality in \eqref{ub:e22} therefore forces equality throughout \eqref{ub:weight} for every choice. On entry $f$ exceeds its lower bound by $p+\ell-m_{hd}\ge2\ell$, and otherwise by $p+\sigma_0$. Hence equality requires $\ell=0$ and $p=m_{hd}$ on entry, or $p=\sigma_0=0$ otherwise.

\medskip\noindent\textbf{Equality in the layer count.}
To prove equality in \eqref{ub:e22}, it suffices to show that
\[
 \sum_{t=1}^a R_t\ge a-(2-\Delta_L)
 \quad\text{and}\quad
 \sum_{t=1}^a R'_t\ge a-(2-\Delta_R).
\]
By Lemma \ref{ub:joint}, $g_h\ge a-2$, with equality only if $G_L=a-1$ and $n_h=1$. Suppose $\Delta_L=2$ or $\delta_h=1$. No vertex in layer $a$ has head $h$. For $G_L=a$ this follows from Lemma \ref{ub:l11}, and for $G_L<a$ such a vertex would yield a full root path of order $a>W_h$. Thus $x_a\le2-\Delta_L$ in all cases. Similarly $z_a\le2-\Delta_R$.

If $\Delta_L=2$ or $\delta_h=1$, a zero $R_t$ with $t\le g_h$ forces strict inequality in the lower bound of \eqref{ub:weight}. Indeed $\rho=1$, so Lemma \ref{ub:l11} gives $n_h=0$, $p>0$ and no red representative of $Q_L$ at $h$ in $D$. As $a\le W_h+1=G_L\le a$, we have $G_L=a$ and $\ell>0$. The assertion follows in either case of the central step.

First suppose $B_a^*\ge2$. At most one of $R_1,\ldots,R_{a-1}$ is zero. This follows from \eqref{ub:e11} up to $g_h$, and if $g_h=a-2$, then $G_L=a-1$ and $R_{a-1}\ge1$. Hence
\[
\sum_{t=1}^a R_t\ge (a-2)+2-x_a\ge a-(2-\Delta_L),
\]
and similarly on the right. By \eqref{ub:e22} equality holds throughout. Each side has a zero below $a$, within the first $g_h$ and $g_d$ layers, respectively. The preceding observation and its reflection therefore imply $\Delta_L=\Delta_R=1$ and $\delta_h,\delta_d\le0$. Also $x_a=z_a=1$.

Let $b$ be the largest index at most $a$ with $B_b^*=1$. If $B_a^*=1$, then $b=a$. Otherwise $B_a^*\ge2$ since layer $a$ contains a crossing vertex. In this case $g_h,g_d\ge a-1$ by Subsection \ref{ub:s9}. Below $a$, a layer with no crossing leaves both central positions unused, so $B_t^*\ge1$ there. Thus a zero below $a$ ensures the existence of $b$.

Layer $b$ contains a unique unmarked crossing vertex $Y$ with representatives at red depth $d$ and blue coordinate $h$ outside the first $b-1$ layers. If $b<a$, then $q_b=1$ and $P_{0,b}=0$, so the two central positions supply these representatives. If $b=a$, then $q_a=1$ by the definition of $a$. For the blue representative use Subsection \ref{ub:s9} when $\Delta_L=1$ and $\delta_h\le0$. Otherwise use $Y=Q_L$ if $G_L=a$, and the blue arc to $f_h$ in Lemma \ref{ub:joint} if $G_L<a$. The red representative follows by reflection.

By Lemma \ref{ub:three}, $R_t,R'_t\ge1$ for $t<b$ with $t\le\min\{g_h,g_d\}$. For $b<a$ this locates both zeros at $b$, since $B_s^*\ge2$ for $b<s\le a$.

It remains to prove the bounds for $b=a$. A zero at $a$ on the left requires $\Delta_L=1$, and similarly on the right. Suppose there is a zero below $a$. By Lemma \ref{ub:three} and $g_h,g_d\ge a-2$, it occurs in layer $a-1$, with, say, $g_h=a-2$. Thus $G_L=a-1$, $n_h=1$, $W_h=a-1$ and $e_L>0$ by \eqref{ub:e15}, Subsection \ref{ub:s9} and Lemma \ref{ub:joint}. In particular $\Delta_L=2$.

Lemma \ref{ub:l11} excludes a head mark at $h$ in layer $G_L=a-1$. Hence $x_{a-1}=x_a=0$ and $R_{a-1}\ge1$ since $Q_L$ is crossing. Thus $R'_{a-1}=0$ and $z_{a-1}=1$. We have $g_d\ge a-1$, for otherwise $G_R=a-1$ and $z_{a-1}=0$. The reflected triple \eqref{ub:e11} in layer $a-1$ excludes $z_a=1$. Indeed, such a mark would represent $Y$ in blue at $d$ in layer $a$, and its red representative at $d$ already lies outside the first $a-1$ layers. Hence $R'_{a-1}$ is the only zero on either side through layer $a$.

We need only show that $\Delta_R=1$. Suppose instead that $\Delta_R=2$. By the reflected observation following \eqref{ub:e22}, $p>0$, $G_R=a$ and $Y=Q_R$ has no blue representative at $d$ in $D$. The root path to $Y$ attains both initial values with a deduction. Use it for both records. If it enters $(h,d)$, the lower bound in \eqref{ub:weight} differs from $f$ by at least $2\ell$. Otherwise all arcs from $Y$ to the cell are red, so $m_{hd}\le1$. Keep both paths, restoring only the row deduction if $m_{hd}=1$. Counting only the row in the proof of \eqref{ub:weight} gives $f\le\lambda+e_R$, as $\eta=0$. Thus the upper bound exceeds $f$ by at least $e_L\ge1$, and the lower bound differs from $f$ by at least $p\ge1$. In either case the two differences total at least two. But $\sum_t(R_t+R'_t)\ge2a-1$, so the difference in \eqref{ub:e22} is at most one. This contradiction proves the two bounds.

Combining the two bounds with \eqref{ub:e22}, we obtain
\[
 2a-\eta\le\sum_{t=1}^a(R_t+R'_t)\le\sum_t(R_t+R'_t)\le2a-\eta-2(m'-m).
\]
Since $m'\ge m$, we have $m'=m$ and equality holds throughout, including in \eqref{ub:weight}. All terms above $a$ vanish. In the first $a$ layers we found at most $2-\Delta_L$ zeros on the left and at most $2-\Delta_R$ on the right. Each nonzero term is at least one. Equality therefore forces both numbers of zeros to attain their bounds and all nonzero terms to equal one. Since $\sum_t R_t=T+Z$, $\sum_t R'_t=T+X$ and $T+p=3-\eta$, we have $X=a-1+p-\Delta_L$ and $Z=a-1+p-\Delta_R$.

If $\Delta_L=\delta_h=1$, then $e_L=0$ and $G_L=g_h=a$ by Lemma \ref{ub:joint} and \eqref{ub:e15}. The zero on this side contradicts the observation following \eqref{ub:e22}. Hence $D_L,D_R>0$ by symmetry. Thus $h,k\ge2$, both $i,j$ exist and $g_i,g_j\le a$.

\medskip\noindent\textbf{The first missing mark.}
We shall find a row and a column whose gains are all one. Let $t$ be the least $s\in[a]$ with $x_sz_s=0$. We show that $t$ exists, $t\le\min\{g_h,g_d\}$ and either $t<b$ or $t=b=a$.

If $\eta+e_L+e_R=0$, then $\Delta_L=\Delta_R=2$ and $e_L=e_R=0$. By Lemma \ref{ub:joint} and Subsection \ref{ub:s9}, $G_L=G_R=g_h=g_d=a$. Thus $x_a=z_a=0$, $t\le a$ and $B_a^*=R_a=1$, so $b=a$.

Suppose $\eta+e_L+e_R>0$. On entry both new values would exceed $a\ge g_i,g_j$, so $\lambda\ge2$ by Lemma \ref{ub:l15}(ii). As $f=2$ on entry, this contradicts equality in \eqref{ub:weight}. Hence neither path enters, and $p=0$. If $\Delta_L=2$ or $\Delta_R=2$, then $X=a-3$ or $Z=a-3$, respectively. Thus $t\le a-2\le\min\{g_h,g_d\}$. If $\Delta_L=\Delta_R=1$, then $X=Z=a-2$ and $t\le a-1\le\min\{g_h,g_d\}$ by Subsection \ref{ub:s9}. In either case $t<a$. If $b<a$, both zeros occur at $b$, so $x_b=z_b=1$. For $b<s\le a$, we have $B_s^*\ge2$ and $R_s=R'_s=1$, so both marks occur there as well. Hence $t<b$.

For $s\le t$ with $s<b$, Lemma \ref{ub:three} excludes zeros since $s\le\min\{g_h,g_d\}$. If $s=t=b=a$, then $B_a^*=1$ and $x_a=z_a=0$. Hence $R_s=R'_s=1$ and $x_s=z_s$ for all $s\le t$. In particular, both marks are missing at $t$, $B_t^*=1$ and $B_s^*=2$ for $s<t$.

If $t=a$, we already know $\Delta_L=\Delta_R=2$ and $e_L=e_R=0$. We claim that the same holds for $t<a$. In this case $t<b$, so Lemma \ref{ub:three} applied to $t$ and $Y$ gives $Y\in(d,h)$. Neither mark can extend to $(d,h)$, so $b=a$, since otherwise both marks occur at $b$. Now $g_h=g_d=a$. By Lemma \ref{ub:three} there is no zero below $a$, and $x_a=z_a=0$. Hence $\eta=0$.

Still assuming $t<a$, we have $g_i,g_j<a$. Indeed, since $\Delta_L=2$, layer $a$ has no vertex with head $h$, as shown above. If $g_i=a$, Lemma \ref{ub:l8} gives $r_{y_i}\ge h$. Thus $y_i$ is a crossing vertex with tail $i<h$. But $Y\in(d,h)$ is the only crossing vertex in layer $a$, since every crossing arc extends to $Y$. This contradiction proves $g_i<a$, and reflection gives $g_j<a$. Now every full record is counted in Lemma \ref{ub:l15}(ii), so $f\le\lambda$. Equality in \eqref{ub:weight} forces $e_L=e_R=0$, as claimed.

In both cases $h-1=X=Z=k-1$ and $t\le X+1=h$. Since $\Delta_L=\Delta_R=2$ and $e_L=e_R=0$, Subsection \ref{ub:s9} and Lemma \ref{ub:joint} yield $G_L=G_R=g_h=g_d=a$ and $g_i,g_j<a$. Hence $Y=Q_L=Q_R$ as $B_a^*=1$.

To use the last assertion of Lemma \ref{ub:three} when $t<a$, we verify that $Y$ has both additional representatives. If $n_h=1$, its red representative at $h$ is $f_h$. If $n_h=0$, its root path is discounted for row $h$. Equality in \eqref{ub:weight} then excludes entry and gives $p=0$. By Subsection \ref{ub:s3} the red representative exists, and by Lemma \ref{ub:l11} it lies outside $U$. The blue representative at $d$ is obtained by reflection.

Apply Lemma \ref{ub:l6} to the root path to $y_h$, of order $g_h=a>g_i$. If $(i,h)$ is nonempty, then $W_i=g_i+1$ and $B_i=0$ by Lemma \ref{ub:l5}. Otherwise $W_i\le g_i$ and $E_i\ge1$. As $\delta_i>0$ and $\delta_i+E_i+S_i\le2$, we have $S_i=0$ in either case. Also $(h,i)$ has a head mark since $e_L=0$. For $t<b$ Lemma \ref{ub:three} gives $g_i<t$. For $t=b=a$ we already have $g_i<a$. By reflection,
\[
 W_i\le g_i+1\le t\le h\quad\text{and}\quad W_j\le g_j+1\le t\le h.
\]

Continue from the central step by Lemma \ref{ub:l4}. In either case $p=\sigma_0$, so all final deficits and all other surpluses vanish. Row $i$ and column $j$ each start with value at most $h$ and reach $m'=2h$ in $h$ steps. Each gain is at most one and hence equals one.

At their intersection $m_{ij}=\alpha_{ij}+\beta_{ij}=2$. Since $j>d$ and $i<h$, both records have already gained. Under the rules of Lemma \ref{ub:l4}, a discounted record can gain only by entering a cell or acquiring a representative. Thus both records are now full. The row end sends no red arc and at most one blue arc to $(i,j)$. By the rule for large cells in Lemma \ref{ub:l4}, the row traverses both vertices and gains two, a contradiction.
\end{proof}

\begin{proof}[Proof of Theorem \ref{thm:main}]
By Theorems \ref{thm:lower} and \ref{thm:upper},
\[
 F(m,m,m')=mm'+2K(m).
\]
Taking $m=n-1$ and $m'=n'-1$ gives the first assertion. Since a square is congruent to $0$ or $1$ modulo $4$, we have $2K(m)=\lfloor(m-3)^2/2\rfloor$. Taking $m'=m=n-1$, we obtain
\[
 \dr(\dP_n,3)=F(n-1,n-1,n-1)+1
 =\left\lfloor\frac{3n^2-12n+18}{2}\right\rfloor+1.
 \qedhere
\]
\end{proof}

\section*{Declaration of competing interest.}
The authors declare that they have no known competing financial interests or personal relationships that could have appeared to influence the work reported in this paper.

\section*{Declaration of generative AI use.}
The authors used ChatGPT (GPT-6) to assist in discussing proof strategies, checking proofs and improving the exposition. It also helped check the contribution of the central cell to the combined gains of its row and column. All mathematical arguments and conclusions included in the manuscript were carefully reviewed and independently verified by the authors, who take full responsibility for the content of the work.

\section*{\bf\Large Availability of Data and Materials}  
Not applicable.

\section*{Acknowledgments}
This research was supported by National Key R\&D Program of China under grant number 2024YFA1013900, NSFC under grant number 12471327, and Stability Support Program for Basic Research under grant number WZJC202601003.

\end{document}